\documentclass[11pt, reqno]{amsart}
\usepackage{mathrsfs}
\usepackage[active]{srcltx}
\usepackage{mathrsfs,amsmath}
\usepackage{mathtools}
\usepackage{longtable}
\usepackage{todonotes}
\usepackage{moreenum}
\usepackage{amssymb}
\usepackage{cite}
\usepackage{lmodern}
\allowdisplaybreaks

\usepackage[dvipsnames]{xcolor}
\definecolor{bluecite}{HTML}{0875b7}

\usepackage[unicode=true,
bookmarksopen={true},
pdffitwindow=true,
colorlinks=true,
linkcolor=bluecite,
citecolor=bluecite,
urlcolor=bluecite,
hyperfootnotes=false,
pdfstartview={FitH},
pdfpagemode= UseNone]{hyperref}

\newcommand{\R}{\mathbb{R}}
\usepackage[left=3cm,right=3cm,top=3.0cm,bottom=3.0cm]{geometry}
\usepackage{marginnote}
\usepackage[normalem]{ulem}

\newtheorem{theorem}{Theorem}[section]
\newtheorem{example}[theorem]{Example}
\newtheorem{proposition}[theorem]{Proposition}
\newtheorem{lemma}[theorem]{Lemma}
\newtheorem{corollary}[theorem]{Corollary}
\newtheorem{definition}[theorem]{Definition}
\newtheorem{remark}[theorem]{Remark}

\numberwithin{equation}{section}

\usepackage{bbm}  
\usepackage{dsfont}


\title{Variation of curves and rigidity of Wasserstein spaces}
\author[Eric Str\"oher]{Eric Str\"oher}
\address{Eric Str\"oher, Universit\"at Bern\\ Mathematisches Institut (MAI)\\ Sidlerstrasse 12\\ 3012 Bern\\ Schweiz}
\email{eric.stroeher@unibe.ch}

\thanks{E. Str\"oher is supported by the Swiss National Science Foundation, Grant Nr. {200020\_228012}.}

\begin{document}

\begin{abstract}
In recent years, various authors have studied the isometry group of $p$-Wasserstein spaces, mostly over geodesic metric spaces. 
We introduce a new technique, the study of the $p$th variation of a curve, to study the rigidity of $p$-Wasserstein spaces over more general metric spaces proving the isometric rigidity of any compact subset of the real line for non-even parameters $p>1$.
\end{abstract}
\maketitle 

\section{Introduction}
Given a parameter $p\geq 1$, every Polish metric space $(X, d)$ gives rise to a metric space on the set of the probability measures over $X$ with finite $p$-moment, where the distance function originates from the theory of optimal mass transport. 
That is, we define the $p$-Wasserstein space $\mathcal{W}_p(X, d)$ as the set of Borel probability measures $\mu\in \mathcal{P}(X)$ such that 
$$
\int_{X}d^p(x, x_0)d\mu(x)<\infty
$$ for some $x_0 \in X$ and equip it with the Wasserstein distance 
$$
d_{\mathcal{W}_p}(\mu, \nu)= \left( \inf_{\pi \in \Pi (\mu, \nu)} \int_{X \times X}d^p(x, y)d\pi(x, y) \right)^{\frac{1}{p}},
$$ where $\Pi(\mu, \nu)$ is the set of transport plans between $\mu$ and $\nu$, i.e. the set of probability measures $\pi \in \mathcal{P}(X \times X)$ such that $p_{1\#}\pi=\mu$ and $p_{2\#}\pi=\nu$, with $p_1(x, y)=x$ and $p_2(x, y)=y$.

It is well known that the Wasserstein space inherits a number of properties from its base space; for example if $(X, d)$ is complete, compact or geodesically complete, then $\mathcal{W}_p(X, d)$ has the same property. We refer to \cite{ABS} or \cite{villani_optimal_2009} for a general overview of known results on Wasserstein spaces.

Recent results have shown a growing interest in the relation between the set of isometries of $(X, d)$ and of $\mathcal{W}_p(X, d)$. Any isometry $\phi$ of $X$ (that is a map $\phi: X \to X$ which is distance preserving and surjective) gives rise to an isometry of the Wasserstein space by defining $\Phi=\phi_{\#}$, where for any map $T: X \to X$ we define the push-forward map $T_{\#}: \mathcal{P}(X) \to \mathcal{P}(X)$ as 
$$
T_{\#}(\mu)(A)=\mu(T^{-1}(A)),
$$for any Borel set $A \subset X$. Thus the set of isometries of $X$ can be embedded into the set of isometries of $\mathcal{W}_p(X, d)$. A natural question to ask is wether for a given metric set the two set of isometries are equal, or if the Wasserstein space admits isometries which do not originate from an isometry of the base space. We call isometries $\Phi$ of the Wasserstein space which can be written as $\Phi=\phi_{\#}$ trivial isometries; if a Wasserstein space only admits trivial isometries, we call it isometrically rigid.

The first result on this topic was given by Kloeckner, who proved in \cite{kloeckner_geometric_2010} that the $2$-Wasserstein space over a Euclidean $n$-dimensional space admits non-trivial isometries, obtained for example by rotating a measure around its own center of mass. Geh\'er, Titkos and Virosztek proved in \cite{geher_isometry_2022} that the same is true for any Hilbert space, and Che, Galaz-Garc\'ia, Kerin and Santos-Rodr\'iguez showed in \cite{che_isometric_2026} that the result still holds whenever $X$ can be written as the direct product of a Hilbert space $H$ and any proper metric space $Y$. A second kind of non-trivial isometries was shown to exist over the compact set $[0,1]$ for $p=1$ in \cite{geher_isometric_2020} by Geh\'er, Titkos and Virosztek, where the corresponding Wasserstein space admits isometries which split Dirac masses, e.g. $\Phi(\delta_{1/2})=\frac{1}{2}\delta_0 + \frac{1}{2}\delta_1$. 

Despite these initial results, most studied metric spaces have been shown to only possess trivial isometries. For example, when $p=2$, the isometry groups of $2$-Wasserstein spaces coincide with the isometry group of their base space whenever $(X, d)$ is either a negatively curved Hadamard space, as shown by Bertrand and Kloeckner in \cite{bertrand_geometric_2012}, or a positively curved Riemannian manifold, proven in \cite{santos-rodriguez_isometries_2022} by Santos-Rodr\'iguez. Furthermore, the examples of non-rigidity described above depend heavily on the value of $p$. Indeed, Geh\'er, Titkos and Virosztek showed in \cite{geher_isometric_2020} and \cite{geher_isometry_2022} that whenever the parameter $p$ is not equal to $2$ (respectively not equal to $1$), the Wasserstein space $\mathcal{W}_p(X, d)$ over Hilbert spaces $(X, d)$ (respectively the unit interval $[0,1]$) is isometrically rigid. Building on these results, Balogh, Str\"oher, Titkos and Virosztek showed in \cite{stroeher_wasserstein_smooth} that for any $p \neq 2$, $\mathbb{R}^n$ equipped with any sufficiently smooth norm metric gives rise to an isometrically rigid Wasserstein space. In more exotic cases, Balogh, Titkos and Virosztek proved the rigidity of $p$-Wasserstein spaces over the Heisenberg group when $p>1$ in \cite{balogh_heisenberg_2025}, and in \cite{balogh_isometric_2026} for more general Carnot groups if $p=1$.

All of these results studied metric spaces which have very regular structure, and are at least geodesically complete. This fact plays a significant part in their proofs, as being able to characterize measures using geodesics (which are metrically defined curves) is a helpful tool to describe distance-preserving functions such as isometries. A few authors proved rigidity over non-geodesic spaces, e.g. Kiss and Titkos in \cite{kiss_graph_2022} for a graph metric space, or the Euclidean plane with a single disconnected point in \cite{stroeher_restoring_2026} by Balogh, Str\"oher and Virosztek. However these papers only looked at specific metric spaces; for example, the proof of the rigidity in the second paper relied on pairs of measures admitting a geodesic between them. 

In this paper, we consider metric spaces which are general compact subsets of the real line, such as a union of compact intervals or the Cantor set. As such spaces are usually not geodesic, we introduce a different functional over the spaces of curves, and prove the following theorem.

\begin{theorem}
\label{thm: main theorem}
Let $X$ be a compact subset of the real line, and $d$ the usual distance function restricted to $X$. Then, for any $p>1$ which is not an even integer, the Wasserstein space $\mathcal{W}_p(X, d)$ is isometrically rigid. Furthermore, if $X$ has empty interior, the result holds for any $p>1$. 
\end{theorem} 
As shown by Rouyer \cite{rouyer_generic_2011}, the set of totally disconnected compact metric spaces forms a residual set (that is the complement of meager set) in the space of compact metrics spaces equipped with the Gromov-Hausdorff distance. Thus, for even parameters $p$, our theorem shows that the set of metric spaces which are compact subsets of the real line and possess a non-rigid Wasserstein space can be at most meager, while giving an explicit construction for a very large set of compact metric spaces with rigid Wasserstein space. 

The failure of the proof in the general case when $p$ is an even integer is a phenomenon which is well known in the mathematical literature. Early examples can be found in the works of Rudin \cite{rudin_1976} or Plotkin \cite{plotkin_continuation_1974}, who proved various properties of $L^p$ spaces under the assumption that $p$ not be an even integer.

In the next section, we study the curves of $\mathcal{W}_p(X, d)$, and define the key functional of this paper. In Section \ref{sec: preserving Diracs}, we show that an isometry of the Wasserstein space will leave Dirac masses globally invariant. The proof of this theorem will be given in Section \ref{sec: preserving finite}, and is based on a characterization of the convex interpolation curves, which is proven in Section \ref{sec: properties give interpolation}. 

\section{Curves in $\mathcal{W}_p(X, d)$}
\label{sec: curves}
\subsection{Wasserstein geodesics}
A powerful tool in the study of the rigidity of Wasserstein spaces (as well as in countless other applications) is given by geodesics. We recall that a curve $\gamma:[a, b] \to Y$ in a general metric space $(Y, d_Y)$ is a geodesic if the length of $\gamma$ is equal to the distance between its endpoints, 
$$
\mathcal{L}(\gamma)=d_Y(\gamma(a), \gamma(b)),
$$
where the length is given by 
$$
\mathcal{L}(\gamma)=\sup_{\Lambda}\sum_{i=0}^{M-1}d_Y(\gamma(\lambda_i), \gamma(\lambda_{i+1})),
$$ and the supremum is taken over the set of finite partitions of $[a,b]$, i.e. $\Lambda=\{\lambda_i\}_{i=0}^M$, $\lambda_{i+1}>\lambda_i$, $\lambda_0=a$ and $\lambda_M=b$. As $\mathcal{L}(\gamma)\geq d_Y(\gamma(a), \gamma(b))$ holds by the triangle inequality for any curve between $\gamma(a)$ and $\gamma(b)$, geodesics are exactly the curves which minimize the length.  

Equivalently, up to reparametrizing $\gamma$ to be defined on $[0,1]$ with constant speed, we say that $\gamma: [0, 1] \to Y$ is a geodesic between $x=\gamma(0)$ and $y=\gamma(1)$ if for any pair $s, t \in [0, 1]$ the equation
$$
d_Y(\gamma(s), \gamma(t))=|t-s|d_Y(x, y)
$$ holds. 

A metric space $(Y, d_Y)$ is said to be geodesical if for any pair $x, y \in Y$, there exists a geodesic $\gamma$ between $x$ and $y$. It is well known that if $(Y, d_Y)$ is a geodesical space, then so is its Wasserstein space. In fact we have the following stronger statement (see \cite{villani_optimal_2009}, Corollary 7.22 and 7.23 for a proof).
\begin{corollary}
\label{cor: villani unique geod}
Let $(X, d)$ be a Polish geodesical space and $p>1$. Given two measures $\mu, \nu \in \mathcal{W}_p(X,d)$, if there is a unique optimal transport plan $\pi$ between $\mu$ and $\nu$ such that for $\pi$-almost every pair $(x, y)$ the geodesic joining $x$ and $y$ is unique, then there is a unique geodesic between $\mu$ and $\nu$, which is given by a displacement interpolation.  
\end{corollary} 
Whereas the standard convex interpolation between two measures is the curve $\gamma(t)=(1-t)\mu + t \mu$, the displacement interpolation is given (at least when the underlying space is a vector space) by $\gamma(t)=p_{t\#}\pi$, where $\pi$ is an optimal transport plan between $\mu$ and $\nu$ and $p_t(x, y)=(1-t)x + ty$. 

When working on subsets of the real line, this result takes on even more importance, as optimal transport plans are unique.
\begin{proposition}
\label{lem: optimal plan on line}
Let $\mu, \nu \in \mathcal{W}_p(\R, |\cdot |)$ with $p>1$. Then the optimal transport plan between $\mu$ and $\nu$ is the unique transport plan characterized by the fact that for any pair of pairs $(x, x'), (y, y') \in \text{supp}(\pi)$, the relation $x<y$ implies $x' \leq y'$
\end{proposition}
\begin{proof}
The uniqueness of optimal transport plans of measures on the real line was shown in \cite{santambrogio_optimal_2015}, Theorem 2.9, while the condition on the support points is a direct consequence of $c$-cyclical monotonicity, see for example Theorem 4.2 and Proposition 4.5 of \cite{ABS}. 
\end{proof}

Thus, when $(X', d)$ is a compact interval, as any measure of $\mu \in \mathcal{W}_p(X, d)$ can be viewed as a measure of $\mathcal{W}_p(\R, |\cdot |)$, two measures $\mu, \nu \in \mathcal{W}_p(X, d)$ are uniquely joined by a displacement interpolation curve. 

This assumption however rests heavily on the fact that $(X', d)$ is geodesic. When considering a  generic closed set $X \subset \R$, while the uniqueness of a geodesic follows by a simple embedding argument, the existence of such a length-minimizing curve depends heavily on the choice of $\mu$ and $\nu$ as well as the geometry of $X$. 
\begin{proposition}
\label{prop: geod_support}
Consider $\mu, \nu \in \mathcal{W}_p(X, d)$, $X \subset \R$ closed, $p>1$ and let $\pi$ be the optimal transport plan between $\mu$ and $\nu$. Then there exists a (unique) geodesic $\gamma$ of $\mathcal{W}_p(X, d)$ between $\mu$ and $\nu$ if and only if for $\pi$-almost every pair $(x, y)$, $x$ and $y$ are joined by a geodesic in $X$.  
\end{proposition} 

\begin{proof}
Using a canonical embedding, we can consider $\mu$ and $\nu$ to be measures of $\mathcal{W}_p(\R, |\cdot |)$, and by Corollary \ref{cor: villani unique geod} and Proposition \ref{lem: optimal plan on line}, there exists a unique geodesic $\tilde{\gamma}(t)$ in $\mathcal{W}_p(\R, |\cdot |)$ between $\mu$ and $\nu$, given by $\tilde{\gamma}(t)=p_{t \#}\pi$. Since any geodesic of $\mathcal{W}_p(X, d)$ can be viewed as a geodesic in the space $\mathcal{W}_p(\R, |\cdot |)$, it remains to show that $p_{t\#}\pi \in \mathcal{W}_p(X, d)$ for all $t \in [0,1]$ if and only if any pair $(x, y) \in \text{supp}(\pi)$ admits a geodesic between $x$ and $y$ in $X$. 

For any pair $(x, y) \in \text{supp}(\pi)$ and any $t \in [0,1]$, consider the element (assuming w.l.o.g that $x \leq y$)
$$z =p_t(x, y) \in [x, y] \subset \R.$$ 
Since $p_{t\#}\pi$ is supported on $z$ and since $X$ is closed, $p_{t\#}\pi \in \mathcal{W}_p(X, d)$ if and only if $p_t(x, y) \in X$ for any pair in the support of $\pi$. In turn, $p_{t}(x, y) \in X$ for all $t \in [0,1]$ if and only if $[x,y] \subset X$, and therefore $x$ and $y$ are joined in $X$ by the geodesic $c(t)=p_t(x, y)$, proving the Proposition. 
\end{proof}

For example, consider $X=[0, \frac{1}{2}] \cup \{1\}$. Then the curve $\gamma(t)=\frac{1}{2}(\delta_{t/2} + \delta_{1})$ is a geodesic in $\mathcal{W}_p(X, d)$ between $\mu=\frac{1}{2}(\delta_{0} + \delta_1)$ and $\nu=\frac{1}{2}(\delta_{\frac{1}{2}} + \delta_1)$. On the other hand, the unique geodesic between $\mu$ and $\delta_1$ of $\mathcal{W}_p([0, 1], |\cdot |)$ is $\tilde{\gamma}(t)=\frac{1}{2}(\delta_t + \delta_1)$; as $\gamma(\frac{2}{3}) \notin \mathcal{W}_p(X, d)$, $\mu$ and $\delta_1$ cannot be connected by a geodesic in $\mathcal{W}_p(X, d)$. 

\subsection{Variation of curves}
The last proposition clearly shows that in the metric spaces considered in this paper, relying on properties of length-minimizing curves will not be enough to show the rigidity of $\mathcal{W}_p(X, d)$. For example, when $X$ is a totally disconnected space such as the Cantor set, the only geodesics of the Wasserstein space are trivial. Even more, in this space no non-trivial curve has a finite length. 

Instead, we will consider a different functional $E$ on the set of curves, and we will use properties of curves approaching a minimum of $E$ to show the rigidity of the Wasserstein space. More precisely, instead of considering the length of a curve we will define its $p$th variation. We now give the relevant definitions. 

\begin{definition}
Let $\mu, \nu \in \mathcal{W}_p(X, d)$. A curve $\gamma:[0, 1] \to \mathcal{W}_p(X, d)$ is said to be $(\mu, \nu)$-admissible if $\gamma(0)=\mu$, $\gamma(1)=\nu$ and
$$
d^p_{\mathcal{W}_p}(\gamma(s), \gamma(t)) \leq |t-s| d^p_{\mathcal{W}_p}(\mu, \nu)
$$ for any $s, t \in [0,1]$. 
\end{definition}
In other words, $\gamma$ is $(\mu, \nu)$-admissible if it starts at $\mu$, ends at $\nu$, and is $\frac{1}{p}$-H\"older continuous with constant $d_{\mathcal{W}_p}(\mu, \nu)$. 

\begin{definition}
Consider a finite $\delta$-partition $\Lambda=\{\lambda_{i}\}_{i=0}^M$ of $[0,1]$ (that is $0=\lambda_0<\lambda_1 <\cdots < \lambda_M=1$ and $\lambda_{i+1}-\lambda_i<\delta$ for any $i <M$). Let $\gamma:[0,1] \to \mathcal{W}_p(X, d)$ be a curve. Then the $p$th-variation of the partition $\Lambda$ of the curve is given by 
$$
E_{\Lambda}(\gamma)=\sum_{i=0}^{M-1}d^p_{\mathcal{W}_p}(\gamma(\lambda_i), \gamma(\lambda_{i+1})).
$$ 

The $p$th-variation of $\gamma$ is given by 
$$
E(\gamma)=\limsup_{|\Lambda| \to 0}E_{\Lambda}(\gamma),
$$
where $|\Lambda|=\max \{\lambda_{i+1}-\lambda_i\}$ is the mesh of $\Lambda$. 
\end{definition}
As $p$ is a fixed constant, we will also simply call $E_{\Lambda}(\gamma)$ the $\Lambda$-variation of $\gamma$ and $E(\gamma)$ the variation of the curve. 
\begin{definition}
For $\mu, \nu \in \mathcal{W}_p(X, d)$, the minimal variation between $\mu$ and $\nu$ is the constant
$$
E(\mu, \nu)=\inf_{\gamma'}E(\gamma'),
$$ where the infimum is taken over all curves $\gamma'$ which are $(\mu, \nu)$-admissible. 
A sequence of $(\mu, \nu)$-admissible curves $\{\gamma_n\}$ is a variation-minimizing sequence if $\lim_{n \to \infty} E(\gamma_n)=E(\mu, \nu)$. 
\end{definition}

We first remark that any two measures $\mu$ and $\nu$ admit at least one admissible curve $\gamma$ which has finite variation, the convex interpolation curve $\gamma(t)=(1-t)\mu + t \nu$. It is clear that $\gamma(t) \in \mathcal{W}_p(X, d)$ for any $t \in [0,1]$; furthermore, considering for any $s \leq t \in [0,1]$ the transport plan 
$$\pi^{s,t}=(1-t)(Id \times Id)_{\#}\mu + (t-s)\pi + s(Id \times Id)_{\#}\nu$$ (where $\pi$ is the optimal transport plan between $\mu$ and $\nu$)
$\pi^{s,t}$ is a transport plan between $\gamma(s)$ and $\gamma(t)$, and 
\begin{equation}
\label{eq: inequ on admissible curve}
d^p_{\mathcal{W}_p}(\gamma(s), \gamma(t)) \leq \iint_{X \times X} d^p(x, y) d\pi^{s,t}(x, y)=(t-s)d^p_{\mathcal{W}_p}(\mu, \nu),
\end{equation} and thus the convex interpolation is an admissible curve. In particular we have the following remark: 
\begin{lemma}
\label{lem: interpolation maximizes distance}
Given two measures $\mu, \nu \in \mathcal{W}_p(X, d)$, the convex interpolation curve $\gamma(t)=(1-t)\mu + t \nu$ is $(\mu, \nu)$-admissible and has finite variation. 
\end{lemma}
\begin{proof}
The admissibility of the convex interpolation follows from the comments above. Given a partition $\Lambda$ of $[0,1]$, we have by equation \eqref{eq: inequ on admissible curve} that 
\begin{align*}
E_{\Lambda}(\gamma)=\sum_{i=0}^{M-1}d^p_{\mathcal{W}_p}(\gamma(\lambda_i), \gamma(\lambda_{i+1})) \leq \sum_{i=0}^{M-1}|\lambda_{i+1}-\lambda_i|d^p_{\mathcal{W}_p}(\gamma(0), \gamma(1))=d^p_{\mathcal{W}_p}(\mu, \nu); 
\end{align*}
since the right side is independent of the partition, we then immediately get that $E(\gamma) \leq d^p_{\mathcal{W}_p}(\mu, \nu)$. 
\end{proof}
As the set of admissible curves with finite variation is always non-empty, it would be a natural step to show the existence of a variation-minimizing curve by the usual direct method of calculus. However, as our variation is defined as a $\limsup$ of a finite sum, it is in general not semi-continuous. As such a variation-minimizing sequence might not converge to a curve which is an actual minimizer. 

Although it is unclear if a minimizer exists, we can give a definite result on its (non)uniqueness, in the sense that no variation minimizer is unique, unless it is also the convex interpolation between its endpoints. More generally, we have the following Lemma. 

\begin{lemma}
\label{lem: reparam minimal effort curves_general} Let $\mu, \nu \in \mathcal{W}_p(X, d)$ and $t_0  \in (0,1)$.
If $\{\gamma_n\}_{n=1}^{\infty}$ is a variation-minimizing sequence between $\mu$ and $\nu$, then there exists a variation-minimizing sequence $\{\gamma_n'\}_{n=1}^{\infty}$ such that $\gamma_n'(t_0)=(1-t_0)\mu + t_0\nu$ for any $n$. 
\end{lemma}
\begin{proof}[Proof of Lemma \ref{lem: reparam minimal effort curves_general}]
Let $\{\gamma_n\}_{n=0}^{\infty}$ be a variation-minimizing sequence. For every $n \in \mathbb{N}$ we construct the curve 
$$
\gamma_n'(t)=
\begin{cases} 
(1-t_0)\mu + t_0 \gamma_n(t/t_0) &\text{ if }0 \leq t \leq t_0 \\
t_0 \nu + (1-t_0)\gamma_n((t-t_0)/(1-t_0)) &\text{ if }t_0 \leq t \leq 1.
\end{cases}
$$
Clearly the curves $\gamma_n'$ satisfy $\gamma_n'(t_0)=(1-t_0)\mu + t_0 \nu$ for any $n \geq 1$. We will now show that this sequence $\{\gamma_n'\}_{n=1}^{\infty}$ is also variation-minimizing.

Let $\delta$ be fixed and consider a $\delta$-partition $\Lambda=\{\lambda_i\}_{i=0}^M$ of $[0,1]$.
We construct the two partitions $\Lambda_1$ and $\Lambda_2$ given by 
$$
\Lambda_1=\{ \lambda \in [0,1] | t_0 \lambda \in \Lambda \} \cup \{1\}, \quad \Lambda_2=\{ \lambda \in [0,1] | (1-t_0)\lambda+t_0 \in \Lambda \} \cup \{0\}. 
$$
These partitions contain all elements of $\Lambda$ smaller than (respectively larger than) $t_0$, rescaled and shifted to be a partition of $[0,1]$. In particular, the meshes of these partitions are $\frac{\delta}{t_0}$ and $\frac{\delta}{1-t_0}$ respectively. 

Let $M_1 \in \mathbb{N}$ be such that $\lambda_i \leq t_0$ whenever $i\leq M_1$ and $\lambda_i \in \Lambda$, and $\lambda_j>t_0$ when $j>M_1$. Then, if we denote $\lambda^1_i$ the elements of $\Lambda_1$, we have
\begin{align*}
\sum_{i=0}^{M_1-1}d^p_{\mathcal{W}_p}(\gamma_n'(\lambda_i), \gamma_n'(\lambda_{i+1}))&\leq t_0 \sum_{i=0}^{M_1-1}d^p_{\mathcal{W}_p}(\gamma_n(\lambda_i/t_0), \gamma_n(\lambda_{i+1}/t_0)) \\
&=t_0 \sum_{i=0}^{M_1-1}d^p_{\mathcal{W}_p}(\gamma_n(\lambda_i^1), \gamma_n(\lambda_{i+1}^1)) \leq t_0 E_{\Lambda_1}(\gamma_n).
\end{align*}
The first inequality simply comes from the fact that 
$$
d^p_{\mathcal{W}_p}((1-c)\mu + c \nu, (1-c)\mu + c \eta) \leq cd^p_{\mathcal{W}_p}(\nu, \eta), 
$$ which in turn follows from the observation that for $\pi_{\nu, \eta}$ an optimal transport plan between $\nu$ and $\eta$, then
$$
\pi=(1-c)(Id \times Id)_{\#}\mu + c \pi_{\nu, \eta}
$$ is a (not necessarily optimal) transport plan between $(1-c)\mu + c \nu$ and $(1-c)\mu + c \eta$. The second inequality follows from the fact that the set $\{\lambda_i\}_{i=0}^{M_1} \subset \Lambda$ is also a subset of $t_0 \Lambda_1$ (with equality if $\lambda_{M_1}=t_0$). 
In a similar way, if $\lambda^2_i$ are the elements of $\Lambda_2$, then  
\begin{align*}
\sum_{i=M_1+1}^{M-1}d^p_{\mathcal{W}_p}(\gamma_n'(\lambda_i), \gamma_n'(\lambda_{i+1})) \leq (1-t_0) E_{\Lambda_2}(\gamma_n).
\end{align*}

We can also bound $d^p_{\mathcal{W}_p}(\gamma_n'(\lambda_{M_1}), \gamma_n'(\lambda_{M_1+1}))$ in the following way: if $\pi_{M}$ is an optimal transport plan between $\mu$ and $\gamma_n((\lambda_{M+1}-t_0)/(1-t_0))$ and $\pi_{M+1}$ is an optimal transport plan between $\gamma_n(\lambda_M/t_0)$ and $\nu$, then $\pi=(1-t_0)\pi_{M} + t_0 \pi_{M+1}$ is a transport plan between $\gamma_n'(\lambda_{M_1})$ and $ \gamma_n'(\lambda_{M_1+1})$, and, using the admissibility of $\gamma_n$ we have the estimate 
\begin{align*}
&d^p_{\mathcal{W}_p}(\gamma_n'(\lambda_{M_1}), \gamma_n'(\lambda_{M_1+1}))  \\
\leq &(1-t_0)d^p_{\mathcal{W}_p}\left(\gamma_n(0), \gamma_n\left(\frac{\lambda_{M+1}-t_0}{1-t_0}\right)\right) + t_0d^p_{\mathcal{W}_p}\left(\gamma_n\left(\frac{\lambda_M}{t_0}\right), \gamma_n(1)\right) \\
\leq &(1-t_0)\left( \frac{(\lambda_{M+1}-t_0)}{1-t_0}-0 \right) d^p_{\mathcal{W}_p}(\mu, \nu) + t_0 \left( 1-\frac{\lambda_M}{t_0}\right)d^p_{\mathcal{W}_p}(\mu, \nu)=(\lambda_{M+1}-\lambda_{M})d^p_{\mathcal{W}_p}(\mu, \nu).
\end{align*}

Assume w.l.o.g that $E_{\Lambda_2}(\gamma_n) \leq E_{\Lambda_1}(\gamma_n)$. Then we have that 
\begin{align*}
&E_{\Lambda}(\gamma_n')=\sum_{i=0}^{M-1}d^p_{\mathcal{W}_p}(\gamma_n'(\lambda_i), \gamma_n'(\lambda_{i+1})) \\
=&\sum_{i=0}^{M_1-1}d^p_{\mathcal{W}_p}(\gamma_n'(\lambda_i), \gamma_n'(\lambda_{i+1})) +\sum_{i=M_1+1}^{M-1}d^p_{\mathcal{W}_p}(\gamma_n'(\lambda_i), \gamma_n'(\lambda_{i+1})) + d^p_{\mathcal{W}_p}(\gamma_n'(\lambda_{M_1}), \gamma_n'(\lambda_{M_1+1})) \\
\leq& t_0 E_{\Lambda_1}(\gamma_n) + (1-t_0) E_{\Lambda_2}(\gamma_n)+ d^p_{\mathcal{W}_p}(\gamma_n'(\lambda_{M_1}), \gamma_n'(\lambda_{M_1+1})) \\
\leq& E_{\Lambda_1}(\gamma_n) + (\lambda_{M+1}-\lambda_{M})d^p_{\mathcal{W}_p}(\mu, \nu) \leq E_{\Lambda_1}(\gamma_n) + \delta d^p_{\mathcal{W}_p}(\mu, \nu)
\end{align*}

If $\Lambda$ has a mesh of $\delta$, then $\Lambda_1$ has a mesh of $\delta/t_0$, and in particular $\limsup_{|\Lambda|\to 0}E_{\Lambda}(\gamma_n)=\limsup_{|\Lambda| \to 0}E_{\Lambda_1}(\gamma_n)$, and thus taking the $\limsup$ on both sides gives that 
\[
E(\gamma_n') \leq E(\gamma_n).
\] Therefore $E(\mu, \nu) \leq \liminf_{n \to \infty}E(\gamma_n') \leq \lim_{n \to \infty}E(\gamma_n)=E(\mu, \nu)$, and $\{\gamma_n'\}$ is a variation-minimizing sequence.
\end{proof}

\subsection{Of interior and residual points}
In the beginning of this section we saw that two measures cannot be connected by a geodesic unless the optimal transport plan is supported on pairs connected by an interval of $X$. On the other hand, it is easy to see that along a connected interval, mass can be transported without adding to the variation of the curve, e.g. when the curve is differentiable.
Thus we will work in this paper with both minimizers of both functionals, depending on the nature of the support of the considered measures. We now introduce some notation.

\begin{definition}
A closed interval $I\subset X$ is a maximal interval of $X$ if $I$ is non-degenerate (i.e. does not consist of a single point) and such that there exists no interval $I' \subset X$ with $I \subsetneq I'$. A point $x \in X$ which is in the interior of a maximal interval is called an \textit{interior point} while the endpoints of a maximal interval are called the \textit{left} respectively \textit{right endpoints} of $X$. The remaining points of $X$, which do no lie on a non-degenerate interval, are called \textit{residual points}. 
\end{definition}
Note that a point $x \in X$ is interior according to this definition if and only if it is in the interior of $X$. 

In Section \ref{sec: potentials} we will recall previous results showing that mass concentrated on interior points can be fixed by a metric function. As changing mass on residual points strictly increases the variation of a corresponding curve, the proof of Theorem \ref{thm: main theorem} will be obtained by studying variation-minimizing sequences on specific pairs of measures, introduced in Section \ref{sec: preserving finite}. 
 
\section{Preservation of Dirac masses}
\label{sec: preserving Diracs}
A common strategy to study the rigidity of the Wasserstein space is to first evaluate the image of Dirac masses by isometries. In this section we will show that for any $x \in X$, the image of a Dirac mass $\Phi(\delta_x)$ will be another Dirac mass $\delta_y$. Defining the function $\psi: X \to X$ by the relation $\Phi(\delta_x)=\delta_{\psi(x)}$, it is easy to see that $\psi$ is an isometry of $X$; thus we have that $\tilde{\Phi}:=\psi_{\#}^{-1} \circ \Phi$ is again an isometry on the Wasserstein space such that $\tilde{\Phi}(\delta_x)=\delta_x$ for any $x \in X$. 

Since we assume that the set $X$ is a compact subset of the real line, there exist $x_I$ and $x_F \in \R$ such that $x_I, x_F \in X$ and $X \subset [x_I, x_F]$. If $X$ consists of a unique point, the result of Theorem \ref{thm: main theorem} is immediate. Thus we will assume in the rest of the paper that $X$ consists of at least two points, and by translating and rescaling we can assume that $X \subset [0,1]$, with $0, 1 \in X$. 

The following Lemma holds for any $X \subset [0, 1]$ and gives a characterization of Dirac masses.
\begin{lemma}
\label{lem: Dirac saturates}
For $p>1$, a measure $\eta \in \mathcal{W}_p(X, d)$ saturates the triangle equality
\begin{equation}
\label{eq: equality}
d_{\mathcal{W}_p}(\delta_{0}, \eta) + d_{\mathcal{W}_p}( \eta, \delta_1)=d_{\mathcal{W}_p}(\delta_0,\delta_1)
\end{equation}
if and only if $\eta=\delta_{x}$ is a Dirac measure for some $x \in X$. 
\end{lemma}

\begin{proof}
We start by proving the Lemma in the special case $X'=[0,1]$. Since $(X', |\cdot |)$ is a geodesic space, $\mathcal{W}_p(X', |\cdot |)$ is also geodesic, and there exists a geodesic $\gamma$ between $\delta_{0}$ and $\delta_{1}$. Since $p>1$, we can use Corollary \ref{cor: villani unique geod} to show that this geodesic is unique and given by $\gamma(t)=\delta_{t}$.

If $\eta$ satisfies equality \eqref{eq: equality}, then $\eta$ must lie on the geodesic between $\delta_{0}$ and $\delta_{1}$. Indeed, consider the geodesics $\gamma_1$ between $\delta_{0}$ and $\eta$, and $\gamma_2$ between $\eta$ and $\delta_{1}$, and set $\tilde{\gamma}$ to be the concatenation of $\gamma_1$ and $\gamma_2$, $\tilde{\gamma}=\gamma_1 \cup \gamma_2$. Then 
$$
\mathcal{L}(\tilde{\gamma})=\mathcal{L}(\gamma_1) + \mathcal{L}(\gamma_2)=d_{\mathcal{W}_p}(\delta_0, \eta) + d_{\mathcal{W}_p}(\eta, \delta_1)=d_{\mathcal{W}_p}(\delta_0, \delta_1)
$$ and $\tilde{\gamma}$ is a geodesic between $\delta_{0}$ and $\delta_{1}$; by uniqueness $\tilde{\gamma}=\gamma$. Therefore $\eta$ lies on the geodesic $\gamma$ and can be written as $\eta=\delta_{x}$ for some $x \in [0,1]$.

When $X$ is a general subset of $[0,1]$, we notice that a measure $\eta \in \mathcal{W}_p(X, d)$ satisfies \eqref{eq: equality} if and only if its embedding into $\mathcal{W}_p([0,1], |\cdot |)$ satisfies the same equality; thus it follows from the observation above that $\eta$ satisfies \eqref{eq: equality} if and only $\eta=\delta_x$ for some $x \in X$.  
\end{proof}
With this characterization depending only on the Diracs at the endpoints, and since the endpoint Diracs can easily be characterized themselves, we get the following Proposition.
\begin{proposition}
\label{prop: preserving Diracs}
Let $p>1$ and $\Phi: \mathcal{W}_p(X, d) \to \mathcal{W}_p(X, d)$ be an isometry of the Wasserstein space. Then, up to composing with a trivial isometry, Dirac masses are preserved by $\Phi$, that is $\Phi(\delta_x)=\delta_x$. 
\end{proposition}

\begin{proof}
We first show that the Dirac masses at the end points $0$ and $1$ are preserved. Indeed, since $X \subset [0,1]$, for any measures $\mu, \nu \in \mathcal{W}_p(X, d)$, we have that $d_{\mathcal{W}_p}(\mu, \nu) \leq |1-0|=1$, with equality if and only if $\{\mu, \nu \}=\{\delta_{0}, \delta_{1}\}$. Since isometries preserve distances, we get
$$
d_{\mathcal{W}_p}(\Phi(\delta_{0}), \Phi(\delta_{1})) =d_{\mathcal{W}_p}(\delta_{0}, \delta_{1})=1,
$$ proving that $\{\Phi(\delta_{0}), \Phi(\delta_{1})\}=\{\delta_{0},\delta_{1}\}$. 

We now show that $\Phi$ globally preserves Dirac masses. Consider $x \in X$; it is easy to see that the Dirac mass $\delta_x$ saturates the triangle inequality:
$$
d_{\mathcal{W}_p}(\delta_0, \delta_x) + d_{\mathcal{W}_p}(\delta_x, \delta_1)=1.
$$ Since $\Phi$ is an isometry of the Wasserstein space, we then also have that 
$$
d_{\mathcal{W}_p}(\Phi(\delta_0), \Phi(\delta_x)) + d_{\mathcal{W}_p}(\Phi(\delta_x), \Phi(\delta_1))=
d_{\mathcal{W}_p}(\delta_0, \delta_x) + d_{\mathcal{W}_p}(\delta_x, \delta_1)=1.
$$
As we already showed that $\{\Phi(\delta_{0}), \Phi(\delta_{1})\}=\{\delta_{0},\delta_{1}\}$, we get 
$$
d_{\mathcal{W}_p}(\delta_0, \Phi(\delta_x)) + d_{\mathcal{W}_p}(\Phi(\delta_x), \delta_1)=1.
$$ By Lemma \ref{lem: Dirac saturates}, there thus exists $x' \in X$ such that $\Phi(\delta_x)=\delta_{x'}$, and Dirac masses are globally preserved under the isometry $\Phi$. 

To finish the proof, set $\psi: X \to X$ by the relation $\Phi(\delta_x)=\delta_{\psi(x)}$. Since $\Phi$ is an isometry on the Wasserstein space, it easily follows that $\psi$ is an isometry on $X$. Thus the function $\tilde{\Phi}: \mathcal{W}_p(X, d) \to \mathcal{W}_p(X, d)$ defined by $\tilde{\Phi}=\psi^{-1}_{\#} \circ \Phi$ is an isometry of the Wasserstein space such that $\tilde{\Phi}(\delta_x)=\delta_x$, proving the Proposition. 
\end{proof}

\begin{remark}
The previous two results do not hold in its generality when $p=1$. 
\end{remark}
Indeed, if we consider $X=[0,1]$, then in fact any measure $\eta \in \mathcal{W}_1([0,1], |\cdot |)$ satisfies the equality \eqref{eq: equality}. Thus Proposition \ref{prop: preserving Diracs} does not hold when $X=[0,1]$, as was shown in \cite{geher_isometric_2020} where the authors explicitly described the mass-splitting isometries.

A question which has started to arise in parallel to the isometry problem of Wasserstein spaces is the \textit{recovery question:} given two isometric Wasserstein spaces, are their base spaces also isometric? When a class of Wasserstein space allows for a characterization of Dirac masses, the answer can easily seen to be yes, as for example in the proposition below; however, even in the mass-splitting case, no negative example have been found. 

\begin{proposition}
Let $(X, d_X), (Y, d_Y)$ be two compact subsets of the real line. If for $p>1$ the Wasserstein spaces are isometric, $\mathcal{W}_p(X, d_X)\simeq \mathcal{W}_p(Y, d_Y)$, then $(Y, d_Y)$ is isometric to $(X, d_X)$.
\end{proposition} 
\begin{proof}
Let $\Phi$ be an isometry between $\mathcal{W}_p(X, d_X)$ and $\mathcal{W}_p(Y, d_Y)$. It is enough to show that $\Phi$ and $\Phi^{-1}$ send Dirac masses onto Dirac masses. If this is the case, we can define the function $\psi: X \to Y$ by the relation $\Phi(\delta_x)=\delta_{\psi(x)}$, which can easily be proven to be an isometry. The proof will be similar to the proof of Proposition \ref{prop: preserving Diracs}. 

Denote $0_X, 0_Y$ the smallest elements of $X$ and $Y$ respectively, and $1_X, 1_Y$ their largest elements. Then $\Phi$ sends $\delta_{0_X}$ and $\delta_{1_X}$ onto $ \delta_{0_Y}$ and $\delta_{1_Y}$, as these are the respective pairs of measures which maximize the distance between elements of their respective Wasserstein spaces. 

Consider $x \in X$. By Lemma \ref{lem: Dirac saturates}, we have that 
$$
d_{\mathcal{W}_p}(\delta_{0_X}, \delta_{x}) + d_{\mathcal{W}_p}( \delta_{x}, \delta_{1_X})=d_{\mathcal{W}_p}( \delta_{0_X}, \delta_{1_X}).  
$$ Then the image of its Dirac mass satisfies
$$
d_{\mathcal{W}_p}(\delta_{0_Y}, \Phi(\delta_{x})) + d_{\mathcal{W}_p}(  \Phi(\delta_{x}), \delta_{1_Y})=d_{\mathcal{W}_p}( \delta_{0_Y}, \delta_{1_Y}),   
$$ using that $\{\Phi(\delta_{0_X}), \Phi(\delta_{1_X})\}=\{\delta_{0_Y}, \delta_{1_Y}\}$. Lemma \ref{lem: Dirac saturates} then gives that $\Phi(\delta_x)$ is again a Dirac mass; by the previous remark, this shows the proposition. 
\end{proof}

\section{Potential functions on intervals}
\label{sec: potentials}
 In this section we recall results from \cite{geher_isometry_2022} which show that isometries preserve mass on interior points of $X$. 

We consider for any $\mu \in \mathcal{W}_p(X, d)$ the potential function $\mathcal{T}_{\mu}: X \to \R$ defined by
$$\mathcal{T}_{\mu}(x)=d^p_{\mathcal{W}_p}(\mu, \delta_x)=\int_X d^p(x, y)d\mu(y).$$ 

Assume that $p$ is not even, define $k=\lceil p/2 \rceil$, and consider for some $\varepsilon>0$ the function $F: \R \times ([-\varepsilon, \varepsilon]\setminus \{0\}) \to \R$ , 
$$
F(x, h)=\frac{\sum_{j=0}^{2k} \binom{2k}{j}(-1)^j |x+(k-j)h|^p}{\left(\sum_{j=0}^{2k} \binom{2k}{j}(-1)^j |k-j|^p \right)|h|^p}. 
$$
In \cite{geher_isometry_2022}, the authors showed that for any parameter $p>1$ which is not an even integer the limit of this function as $h$ goes to zero is $\lim_{h \to 0}F(x, h)=\chi_{\{0\}}(x)$, the characteristic function of $0$. 

From this, we can give the following Lemma.
\begin{lemma}
\label{lem: mass on interior}
If $x$ is an interior point of $X$ and $p>1$ is not an even integer, then for any isometry which preserves Diracs, we have $\Phi(\mu)(\{x\})=\mu(\{x\})$.  
\end{lemma}
\begin{proof}
Since $\Phi$ preserves Dirac masses, we get for any $x \in X$ that 
$$d^p_{\mathcal{W}_p}(\mu, \delta_x)=d^p_{\mathcal{W}_p}(\Phi(\mu), \Phi(\delta_x))=d^p_{\mathcal{W}_p}(\Phi(\mu), \delta_x),
$$
and thus $\mathcal{T}_{\mu}(x)=\mathcal{T}_{\Phi(\mu)}(x)$. 
Now consider for the quantity 
\begin{align*}
\mathcal{F}_{\mu, x}(h)=\int_X F(x-y, h)d\mu(y)&=\frac{\sum_{j=0}^{2k} \binom{2k}{j}(-1)^j \displaystyle \int_X d^p(x+(k-j)h, y) d\mu(y)}{\left(\sum_{j=0}^{2k} \binom{2k}{j}(-1)^j |k-j|^p |h|^p\right)} \\
&=\frac{\sum_{j=0}^{2k} \binom{2k}{j}(-1)^j \mathcal{T}_{\mu}(x+(k-j)h))}{\left(\sum_{j=0}^{2k} \binom{2k}{j}(-1)^j |k-j|^p |h|^p\right)}.
\end{align*}
Since we assumed that $x$ is an interior point, there exists $\varepsilon>0$ such that $x + (k-j)h \in X$ for any $j\leq 2k$ and $|h| \leq \varepsilon$. 
Thus it is easy to see that $\mathcal{F}_{\mu, x}$ is well defined on a set $(-\varepsilon, \varepsilon)$ and that $\mathcal{F}_{\mu, x}(h)=\mathcal{F}_{\Phi(\mu), x}(h)$. It remains to prove that we can exchange the limit and the integral,  
$$\lim_{h \to 0}\mathcal{F}_{\mu, x}( h)=\int_X \lim_{h \to 0}F(x-y, h)d\mu(y);$$ this can easily be done using the Lebesgue convergence theorem, as was shown in \cite{geher_isometry_2022}. 
 Therefore we get that 
$$
\lim_{h \to 0}\mathcal{F}_{\mu, x}( h)=\int_X \lim_{h \to 0}F(x-y, h)d\mu(y)=\int_X\chi_{\{x\}}(y)d\mu(y)=\mu(\{x\}),
$$
proving the lemma. 
\end{proof}
This Lemma gives us a way to control the mass of finitely supported measures located on the interior points of $X$. For that we introduce the following notion. 
\begin{definition}
Consider $\mu \in \mathcal{W}_p(X, d)$. The interior signature of $\mu$ is the function $\sigma_{\mu}: X \to [0,1]$ which associates to any interior point of $X$ the mass $\mu$ located at $x$, that is $\sigma_{\mu}(x)=\mu(\{x\})$. If $x$ is not an interior point, we set $\sigma_{\mu}(x)=0$.    
\end{definition}
From Lemma \ref{lem: mass on interior} is is clear that $\sigma_{\mu}=\sigma_{\Phi(\mu)}$ if $\Phi$ is an isometry of the Wasserstein space which preserves Dirac masses whenever $p>1$ is not an even integer. 

\section{Preservation of finitely supported measures}
\label{sec: preserving finite}
By the result of Section \ref{sec: preserving Diracs}, any isometry of the Wasserstein space can be composed with a trivial isometry to preserve Dirac masses. Thus, if we can show that any isometry for which $\tilde{\Phi}(\delta_x)=\delta_x$ holds for all $x \in X$ is necessarily the identity, then any isometry $\Phi$ can be written as $\Phi=\psi_{\#}$ for some isometry $\psi$ of $X$, proving Theorem \ref{thm: main theorem}. Furthermore, since finitely supported measures are dense in $\mathcal{W}_p(X, d)$ (see for example \cite{villani_optimal_2009}, Theorem 6.18), it is enough to show that $\Phi$ is the identity on this class of measures. That is, we will prove Theorem \ref{thm: main theorem} by showing the following proposition: 
\begin{proposition}
\label{prop: Finite are preserved_bis}
Consider $X \subset [0,1]$ a closed subset of $[0,1]$. Let $p>1$ such that $p$ is not an even integer and $\Phi: \mathcal{W}_p(X, d) \to \mathcal{W}_p(X, d)$ be an isometry of the Wasserstein space for which $\Phi(\delta_x)=\delta_x$ for any $x \in X$. Then, if 
$$\mu=\sum_{i=1}^N m_i \delta_{x_i}$$ is a finitely supported measure (i.e. $\sum_{i=1}^N m_i=1$, $m_i \geq 0$) we have $\Phi(\mu)=\mu$. 
\end{proposition}

A similar approach was used in \cite{balogh_isometric_2026} to show the rigidity of $\mathcal{W}_1(G, d)$ when $G$ is a Carnot group; however, the authors were in this special case able to prove the existence of a unique geodesic in the Wasserstein space between certain measures. 

In the proofs of the following sections we will study admissible curves between specific pairs of measures, which are finitely supported and differ in only one support point. 

\begin{definition}
A pair of measures $(\mu, \nu)$ is called adelphian\footnote{From the greek word for sibling.} if $\mu, \nu$ are finitely supported and satisfy
$$
\mu=\sum_{i=1}^{N-1} m_i \delta_{x_i} + m_N \delta_{x_N}, \quad \nu=\sum_{i=1}^{N-1} m_i \delta_{x_i} + m_N \delta_{y_N}
$$ with $x_i<x_{i+1}$ for all $i\leq N-1$, $x_N<y_N$, $m_i \geq 0$ with $\sum_{i=1}^N m_i=1$. Furthermore, we assume that $x_i$ are never left or right endpoints for any $i<N$, $x_N$ is either a residual point or a left endpoint and $y_N$ is either a residual point or a right endpoint. 
\end{definition}
The specific requirements of $\mu$ and $\nu$ will help us control the evolution of a curve between $\mu$ and $\nu$, and their necessity becomes apparent in the proof of Lemma \ref{lem: outside is non-minimal}. 

The proof of Proposition \ref{prop: Finite are preserved_bis} follows from the following two propositions, which together give a characterization of the convex interpolation between a pair of adelphian measures. 

\begin{proposition}
\label{prop: adelphian measures characterization_general one direction_bis}
Consider $(\mu, \nu)$ an adelphian pair, and let $\gamma$ be the convex interpolation between $\mu$ and $\nu$, i.e. $\gamma(t)=(1-t)\mu + t \nu$ for any $t \in [0,1]$. Then  
\begin{itemize}
\item[(a)] the signature $\sigma_{\gamma(t)}$ is constant;
\item[(b)] for any $s, t \in [0,1]$ the curve satisfies
\begin{equation}
\label{eq: metric condition_bis}
d^p_{\mathcal{W}_p}(\gamma(s), \gamma(t)) =|t-s|d^p_{\mathcal{W}_p}(\mu, \nu);
\end{equation}
\item[(c)] for any $s \in [0, 1]$, there exists a variation-minimizing sequence $\{\gamma_n^{s}\}$ between $\mu$ and $\nu$ such that $\gamma(s)=\gamma_n^{s}(s)$ for any $n$.
\end{itemize}
\end{proposition}
\begin{proof}
The proof of this proposition follows easily from the result established in Section \ref{sec: curves}. Indeed, for any $s \leq t \in [0,1]$, the transport plan 
$$
\pi^{s, t}=\sum_{i=1}^{N-1} m_i \delta_{(x_i, x_i)} + m_N\left((1-t) \delta_{(x_N, x_N)} + (t-s)\delta_{(x_N, y_N)} +s \delta_{(y_N, y_N)} \right)
$$ can easily be seen to be optimal between $\gamma(s)$ and $\gamma(t)$ (for example using Lemma \ref{lem: optimal plan on line}). Therefore the inequality in \eqref{eq: inequ on admissible curve} becomes an equality, proving condition $(b)$.  
Condition $(c)$ immediately follows from Lemma \ref{lem: reparam minimal effort curves_general}. As $\gamma(t)$ is constant everywhere except on $x_N$ and $y_N$, which are by the assumption on $\mu$ and $\nu$ never interior points, the signature of $\gamma(t)$ is constant for any $t$, proving condition $(a)$ and therefore the proposition. 
\end{proof}

\begin{proposition}
\label{prop: adelphian measures characterization_general other direction_bis}
Consider $(\mu, \nu)$ an adelphian pair, and let $\gamma$ be an admissible curve between $\mu$ and $\nu$ such that
\begin{itemize}
\item[(a)] the signature $\sigma_{\gamma(t)}$ is constant;
\item[(b)]
for any $s, t \in [0,1]$ the curve satisfies 
\begin{equation}
d^p_{\mathcal{W}_p}(\gamma(s), \gamma(t)) =|t-s|d^p_{\mathcal{W}_p}(\mu, \nu);
\end{equation}
\item[(c)] for any $s \in [0, 1]$, there exists a variation-minimizing sequence $\{\gamma_n^{s}\}$ between $\mu$ and $\nu$ such that $\gamma(s)=\gamma_n^{s}(s)$ for any $n$.
\end{itemize}
Then $\gamma$ is the convex interpolation curve between $\mu$ and $\nu$. 
\end{proposition}
We postpone the proof of this Proposition to the next section. 
\begin{proof}[Proof of Proposition \ref{prop: Finite are preserved_bis}]
We show that any measure $\mu=\sum_{i=1}^Nm_i \delta_{x_1}$ which is finitely supported is preserved by an isometry $\Phi$ of the Wasserstein space using an induction argument on the number $N$ of support points of $\mu$.
If $\mu$ is a Dirac mass, the result immediately follows by Proposition \ref{prop: preserving Diracs}, proving the initial induction step for $N=1$. 

Assume that any measure $\mu' \in \mathcal{W}_p(X, d)$ supported on at most $N_0 \geq 1$ points satisfies $\Phi(\mu')=\mu'$. Consider 
$$
\mu=\sum_{i=1}^{N_0+1} m_i \delta_{x_i}
$$ a measures supported on $N_0+1$ points (such that $x_i<x_j$ if $i<j$).

We further start the proof with the following additional assumptions:
\begin{itemize}
\item $x_i$ is not an endpoint of $X$ for all $i\leq N_0+1$; 
\item if $x_{N_0}$ is an interior point supported on an interval $I_{N_0}$, no other support point $x_i$ of $\mu$ with $i<N_0$ lies on the same interval $I_{N_0}$ (although $x_{N_0+1} \in I_{N_0}$ is allowed);  
\end{itemize}
we will consider the case of measures which do not satisfy these additional assumptions at the end of the proof.

 Our first step is to construct an adelphian pair of measures $\mu_1$ and $\nu_1$ such that $\mu$ is almost on the interpolation curve between $\mu_1$ and $\nu_1$. More precisely, the interpolation curve will contain an element $\mu_0=\gamma(t_0)$ such that $\mu$ and $\mu_0$ are connected by a geodesic of $\mathcal{W}_p(X, d)$.
 
If $x_{N_0}$ is an interior point on the interval $I_{N_0} \subset X$, we define $x_{N_0}'$ as the left endpoint of $I_{N_0}$; if $x_{N_0}$ is a residual point, we simply set $x_{N_0}'=x_{N_0}$. Similarly we set $y_{N_0}'=x_{(N_0+1)}$ if $x_{(N_0+1)}$ is residual, and $y_{N_0}'$ is the right endpoint of the corresponding supporting interval if $x_{(N_0+1)}$ is an interior point. By our second additional assumption we still have that $x_i<x_{N_0}'<y_{N_0}'$ for any $i<N_0$, and thus the pair
$$
\mu_1'=\sum_{i=1}^{N_0-1}m_i \delta_{x_i} + (m_{N_0} + m_{(N_0+1)})\delta_{x_{N_0}'} \text{ and } \nu_1'=\sum_{i=1}^{N_0-1}m_i \delta_{x_i} + (m_{N_0} +m_{(N_0+1)})\delta_{y_{N_0}'}
$$ forms an adelphian pair of measures supported on $N_0$ points. 

Consider the curve $\gamma(t)=(1-t)\mu_1' + t \nu_1'$. Since $\gamma$ is the convex interpolation curve between an adelphian pair, it satisfies the conditions $(a)$, $(b)$ and $(c)$ of Proposition \ref{prop: adelphian measures characterization_general one direction_bis}. Since all three conditions are completely defined by the metric, the curve $\Phi(\gamma)$ still satisfies the same three conditions. Finally, since $\mu_1'$ and $\nu_1'$ are supported on $N_0$ points, by the induction assumption we have that $\Phi(\mu_1')=\mu_1'$ and $\Phi(\nu_1')=\nu_1'$. Therefore $\Phi(\gamma)$ is a curve between an adelphian pair satisfying conditions $(a)$, $(b)$ and $(c)$ of Proposition \ref{prop: adelphian measures characterization_general other direction_bis}, and thus $\Phi(\gamma)$ is the interpolation curve between $\mu_1'$ and $\nu_1'$; in particular $\Phi(\gamma)(t)=\gamma(t)$ for any $t \in [0,1]$. Setting $t_0= \frac{m_{(N_0+1)}}{m_{N_0} + m_{(N_0+1)}}$, we thus get that $\Phi(\mu_0)=\mu_0$ where 
$$
\mu_0=\gamma(t_0)=\sum_{i=1}^{N_0-1}m_i \delta_{x_1} + m_{N_0}\delta_{x_{N_0}'} + m_{(N_0+1)}\delta_{y_{N_0}'}.
$$

To prove that $\Phi(\mu)=\mu$, we now show that $\mu$ is the only measure which is both geodesically connected to $\mu_0$ and has the signature $\sigma_{\mu}$. First, since $\mu_0$ and $\mu$ are identical on any support point $x_i$ for $i<N_0$, and since $x_{N_0} \neq x_{N_0}'$ implies by construction that $x_{N_0}$ and $x_{N_0}'$ are in the same interval $I_{N_0} \subset X$ (and similar for $x_{(N_0+1)}$ and $y_{N_0}'$), it follows from Proposition \ref{prop: geod_support} that $\mu_0$ and $\mu$ are connected by a geodesic of $\mathcal{W}_p(X, d)$. 

Now consider $\eta$ a measure which is connected by a geodesic to $\mu_0$ and such that $\sigma_{\eta}=\sigma_{\mu}$. 
By Proposition \ref{prop: geod_support}, any geodesic between $\mu_0$ and $\eta$ preserves mass on any residual points $x$, that is $\mu_0(\{x\})=\eta(\{x\})$; since $\mu_0$ and $\mu$ are supported on the same residual points, we also have $\eta(\{x\})=\mu(\{x\})$ on its residual support. Furthermore, if $\sigma_{\eta}=\sigma_{\mu}$, then for any interior point $x \in X$ we have that $\eta(\{x\})=\mu(\{x\})$. Since $\mu$ is finitely supported on  residual and interior points, we also get that $\eta(\{x_1, \dots, x_{N_0+1}\})=\mu(\{x_1, \dots, x_{N_0+1}\})=1$, and thus $\eta=\mu$.  

To finish the preservation of $\mu$ under the additional assumptions it is now enough to notice that on the one hand, since $\mu$ is geodesically connected to $\mu_0$, by the distance preservation of $\Phi$ we have that $\Phi(\mu)$ is also geodesically connected to $\Phi(\mu_0)=\mu_0$. By Lemma \ref{lem: mass on interior}, $\mu$ and $\Phi(\mu)$ have the same signature, and by the previous paragraph this implies that $\Phi(\mu)=\mu$. 

To finish the induction step, we still need to prove that $\mu$ is preserved by $\Phi$ even without the additional assumptions on the support points of $\mu$.

First, consider an interval $I_{N_0}$ such that $x_J, x_{N_0} \in I_{N_0}$ for some $J< N_0$ (which immediately implies that $x_j \in I_{N_0}$ for any $J \leq j \leq N_0$). Then we build the measure 
$$
\mu_0'=\sum_{i=1}^{J-1}m_i \delta_{x_i} + (m_J + m_{J+1} + \dots + m_{N_0}) \delta_{x_{N_0}'} + m_{N_0+1}\delta_{y_{N_0}'}. 
$$
Since $\mu_0'$ is supported on at most $N_0$ points, this measures is preserved under $\Phi$. Then, as $\mu$ is the only measure geodesically connected to $\mu_0'$ with signature $\sigma_{\mu}$, we can conclude as before that $\Phi(\mu)=\mu$. 

Finally, if $\mu$ is supported on endpoints, we can consider the set of perturbed measures $\mu_n$ where any endpoint $x_i$ in the support of $\mu$ is replaced by an interior point $x_i^n$ on the same interval with the same mass $m_i$ such that $d(x_i, x_i^n)<\frac{1}{n}$. Then $\mu_n$ is a measure supported on $N_0+1$ points which are either interior or residual, and by the previous proof we thus have that $\Phi(\mu_n)=\mu_n$. Since $\mu_n$ converges to $\mu$ as $n$ goes to infinity, it is easy to see that $\Phi(\mu)=\mu$, finishing the induction argument, and thus the proof of Proposition \ref{prop: Finite are preserved_bis}.
\end{proof}

By the density of finitely supported measures in $\mathcal{W}_p(X, d)$, Proposition \ref{prop: Finite are preserved_bis} directly implies Theorem \ref{thm: main theorem} for a general compact subset of the real line when $p$ is not an even integer. The other case follows from the following corollary. 

\begin{corollary}
Consider $X \subset [0, 1]$ a compact space with empty interior, and $p>1$ a general parameter. Then the result of Proposition \ref{prop: Finite are preserved_bis} holds.
\end{corollary}
\begin{proof}
The assumption that $p>1$ is not an even integer is only used to assure that $\sigma_{\mu}(x)=\mu(\{x\})$ whenever $x$ is an interior point of $X$. Thus, if we assume that $X$ has empty interior, $\sigma_{\mu} \equiv 0$ for any measure $\mu \in \mathcal{W}_p(X, d)$, and the proof of Proposition \ref{prop: Finite are preserved_bis} holds without any further assumption on $p$. 
\end{proof}

\section{A characterization of the convex interpolation}
\label{sec: properties give interpolation}

To finish the characterization of the convex interpolation curve, we show Proposition \ref{prop: adelphian measures characterization_general other direction_bis},  that is any curve which has properties $(a), (b)$ and $(c)$ in Proposition \ref{prop: adelphian measures characterization_general other direction_bis} is necessarily the convex interpolation. The proof is based on two Lemmata; the first tells us that any curve with property $(b)$ between an adelphian pair cannot change strictly between the support points $x_N$ and $y_N$ without changing strictly outside of the interval, as the strict convexity of the Wasserstein metric then prohibits the curve to be "long" enough. 

\begin{lemma}
\label{lem: inside is outside}
Consider a curve $\gamma$ between an adelphian pair $(\mu, \nu)$ such that 
$$
d^p_{\mathcal{W}_p}(\gamma(s), \gamma(t)) =|t-s|d^p_{\mathcal{W}_p}(\mu, \nu).
$$
If for $t_0$ the measure $\gamma(t_0)$ has mass in the set $(x_N, y_N)$, then it changes mass outside the set $[x_N, y_N]$. That is, if $\gamma(t_0)\big((x_N, y_N)\big)>0$, then there exists a set $A \subset X \setminus [x_N, y_N]$ such that $\gamma(t_0)(A) \neq\gamma(0)(A)$.
\end{lemma} 
To ease notation, we will in the rest of this section consider any interval (open, closed or semi-open) to be intersected with $X$, that is we  write $(x, y)$ instead of $(x, y) \cap X$. 

The second Lemma shows that no curve satisfying properties $(a)$ and $(c)$ of Proposition \ref{prop: adelphian measures characterization_general other direction_bis} can change mass outside of the interval $[x_N, y_N]$. Since we assume that our desired curve has all three properties, it follows that this curve can only change exactly on the support points $x_N$ and $y_N$, from which it will easily follow that the curve is the interpolation. 

\begin{lemma}
\label{lem: outside is non-minimal}
Consider an adelphian pair of measures $(\mu, \nu)$. Assume that $\gamma$ is an admissible curve between $\mu$ and $\nu$ which changes mass outside of $[x_N, y_N]$ at time $t_0$, and assume that $\sigma_{\gamma(t_0)}=\sigma_{\mu}$. Then there exists a constant $C_0>0$ depending only on $\gamma(t_0)$ and $\mu$ such that $E(\gamma) \geq E(\mu, \nu) + C_0$. 
\end{lemma}

\subsection{Proof of Proposition \ref{prop: adelphian measures characterization_general other direction_bis} and of Lemma \ref{lem: inside is outside}}
We now give the short proof of Proposition \ref{prop: adelphian measures characterization_general other direction_bis}. 

\begin{proof}[Proof of Proposition \ref{prop: adelphian measures characterization_general other direction_bis}]
Assume by contradiction that the curve $\gamma$ between the adelphian pair $(\mu, \nu)$ satisfies the properties $(a), (b)$ and $(c)$, but is not the interpolation between $\mu$ and $\nu$. Then there exist three possibilities: 
\begin{enumerate}[label=(\roman*)]
\item There exists $t_0\in [0, 1]$ such that for some $A \subset X \setminus [x_N, y_N]$, $\gamma(t_0)(A)\neq\mu(A)$.
\item There exists $t_0\in [0, 1]$ such that $\gamma(t_0)=\sum_{i=1}^{N-1} m_i \delta_{x_i} + m_N\mu'$, with $\mu'$ supported on $[x_N, y_N]$ and $\mu'\big((x_N, y_N)\big)>0$.
\item There exists $t_0\in [0, 1]$ such that $\gamma(t_0)=\sum_{i=1}^{N-1} m_i \delta_{x_i} + c_1\delta_{x_N} + c_2\delta_{y_N}$ and $c_1 + c_2=m_N$, but $c_1 \neq (1-t_0)m_N$. 
\end{enumerate}
The easiest possibility to eliminate is (iii), since the metric condition $(b)$ gives 
$$d^p_{\mathcal{W}_p}(\mu, \gamma(t_0))=|t_0-0| d^p_{\mathcal{W}_p}(\mu, \nu)=t_0 d^p(x_N, y_N),$$ which directly implies that if  $\gamma(t_0)=\sum_{i=1}^{N-1} m_i \delta_{x_i} + c_1\delta_{x_N} + c_2\delta_{y_N}$, then $c_1=(1-t_0)m_N$. 

If $\gamma(t_0)$ is of the form of (ii), since $\gamma$ satisfies the metric condition $(b)$, Lemma \ref{lem: inside is outside} implies that $\gamma(t_0)$ has a change of mass outside of the interval $[x_N, y_N]$, contradicting our assumption that $\gamma(t_0)_{|X \setminus [x_N, y_N]}=\sum_{i=1}^{N-1} m_i \delta_{x_i}=\mu_{|X \setminus [x_N, y_N]}$. 

Therefore it remains to prove that possibility (i) is, in fact, not possible. Assume that (i) holds, i.e. for some $A \subset X \setminus [x_N, y_N]$ we have $\gamma(t_0)(A)\neq \mu(A)$. Since $\gamma$ satisfies property $(c)$ of Proposition \ref{prop: adelphian measures characterization_general other direction_bis}, there exists a sequence of $(\mu, \nu)$-admissible curves $\{\gamma_n\}_{n=1}^{\infty}$ such that $\gamma_n(t_0)=\gamma(t_0)$ for all $n$ (which in particular implies by condition $(a)$ that $\sigma_{\gamma_n(t_0)}=\sigma_{\mu}$) and $\lim_{n \to \infty}E(\gamma_n)=E(\mu, \nu)$. 

Since for any $n$, $\gamma_n$ is $(\mu, \nu)$-admissible (and has thus $\mu$ and $\nu$ as endpoints) and since $\gamma_n(t_0)(A)=\gamma(t_0)(A)\neq \gamma_n(0)(A)$, 
by Lemma \ref{lem: outside is non-minimal} there exists a constant $C_0^n$ such that $E(\gamma_n) \geq E(\mu, \nu) + C_0^n$. Furthermore, as the constant $C_0^n$ depends only on $\gamma_n(0)=\mu$ and $\gamma_n(t_0)=\gamma(t_0)$, we in fact get that $C_0^n=C_0$, and thus 
$$
\lim_{n \to \infty}E(\gamma_n) \geq \lim_{n \to \infty} E(\mu, \nu) + C_0> E(\mu, \nu),
$$ giving the desired contradiction and proving the proposition.
\end{proof}

Thus it remains to prove Lemmata \ref{lem: inside is outside} and \ref{lem: outside is non-minimal}; we start by the first proof. In this Lemma, the assumption that $p>1$ is essential. Indeed, we can consider the following example, in which a curve which gives mass to the set $(x_N, y_N)$, but not to $X \setminus [x_N, y_N]$, does not satisfy the metric condition $(b)$.
\begin{example}
Consider the curve $\gamma$ between $\mu=\delta_{1/2}$ and $\nu=\delta_{1}$ which first interpolates between $\frac{1}{2}$ and $\frac{3}{4}$ and then between $\frac{3}{4}$ and $1$: 
\begin{align*}
\gamma(t)=\begin{cases}
(1-2t)\delta_{1/2} + 2t \delta_{3/4} &\text{ if } 0 \leq t \leq \frac{1}{2} \\
(2-2t)\delta_{3/4} + (2t-1) \delta_1  &\text{ if } \frac{1}{2} \leq t \leq 1.
\end{cases}
\end{align*}
If $p>1$, then $d^p_{\mathcal{W}_p}(\gamma(s), \gamma(t))=|t-s|d^p_{\mathcal{W}_p}(\mu, \nu)$ holds only if $|t-s|=1$ or $|t-s|=0$. 
\end{example}

For example, if $s, t\leq \frac{1}{2}$, we have that 
\begin{align*}
d^p(\gamma(s), \gamma(t))=2|t-s|\frac{1}{4^p}, 
\end{align*} while $d^p_{\mathcal{W}_p}(\mu, \nu)=\frac{1}{2^p}$. Thus, unless $p=1$ or $t=s$, we have 
$$
d^p(\gamma(s), \gamma(t))<|t-s|d^p_{\mathcal{W}_p}(\mu, \nu). 
$$ 

\begin{proof}[Proof of Lemma \ref{lem: inside is outside}]
Assume by contradiction that $\gamma(t_0)_{|X \setminus [x_N, y_N]}=\gamma(0)_{|X \setminus [x_N, y_N]}$; thus we can write $\gamma(t_0)=(1-m_N)\mu_0 + m_N \mu'$ for $$(1-m_N)\mu_0:=\sum_{i=1}^{N-1} m_i \delta_{x_i}$$ and some measure $\mu'$ supported on $[x_N, y_N]$. Let $z_0 \in (x_N, y_N)$ such that $z_0$ is in the support of $\mu'$, and let $B$ be a small ball around $z_0$ such that $B \subset (x_N, y_N)$ and $d(B, x_N), d(B, y_N)>0$.  Consider the transport plans $\pi_1$ and $\pi_2$ given by 
$$
\pi_1=(1-m_N)(Id \times Id )_{\#}\mu_0 + m_N \pi_{0,1}, \quad \pi_2=(1-m_N)(Id \times Id )_{\#}\mu_0 + m_N \pi_{0,2},  
$$ where $\pi_{0,1}$ and $\pi_{0,2}$ are the optimal (and unique) transport plans between $\delta_{x_N}$ and $\mu'$ respectively between $\mu'$ and $\delta_{y_N}$.  

We define for any transport plan $\pi \in \mathcal{P}(X \times X)$ the Kantorovich cost $K(\pi)$ as 
$$
K(\pi)=\int_{X \times X}d^p(x, y)d\pi(x, y);
$$ in particular a transport plan with marginals $(\mu, \nu)$ satisfies $K(\pi)\geq d^p_{\mathcal{W}_p}(\mu, \nu)$, with equality if and only if $\pi$ is optimal. 

We have for the Kantorovich cost of $\pi_1$ (and similar for $\pi_2$)
\begin{align*}
K(\pi_1)=&m_N K(\pi_{0,1})=m_N\left(d^p(x_N, y_N)\mu'(\{y_N\})+ \int_{(x_N, y_N)}d^p(x_N, z)d \mu'(z) \right).
\end{align*}
Then we can estimate the sum $K(\pi_1)+K(\pi_2)$ by
\begin{align*}
&K(\pi_1)+K(\pi_2) \\
=&m_N \left( d^p(x_N, y_N)\big(\mu'(\{x_N\})+\mu'(\{y_N\})\big)+ \int_{(x_N, y_N)}d^p(x_N, z) + d^p(z, y_N) d \mu'(z) \right)\\
<&m_N d^p(x_N, y_N)\big( \mu'(\{x_N\})+\mu'(\{y_N\}) +\mu'((x_N, y_N))\big) =d_{\mathcal{W}_p}^p(\mu, \nu)
\end{align*}
where we used that for $p>1$, $d^p(x_N,z) + d^p(z, y_N)<d^p(x_N, y_N)$ whenever $z \in (x_N, y_N)$.

Since $\pi_1$ and $\pi_2$ are transport plans, we have 
\begin{align*}
d^p_{\mathcal{W}_p}(\mu, \gamma(t_0)) + d^p_{\mathcal{W}_p}(\gamma(t_0), \nu) \leq K(\pi_1) + K(\pi_2)<d^p_{\mathcal{W}_p}(\mu, \nu)=\left(t_0 + (1-t_0) \right)  d^p_{\mathcal{W}_p}(\mu, \nu).
\end{align*}
As this inequality is strict, the curve $\gamma$ cannot satisfy the metric assumption 
$$
d^p_{\mathcal{W}_p}(\gamma(s), \gamma(t)) =|t-s|d^p_{\mathcal{W}_p}(\mu, \nu)
$$ for all $s,t \in [0,1]$, giving the desired contradiction.
\end{proof}

\subsection{Proof of Lemma \ref{lem: outside is non-minimal}}
We are now ready to prove Lemma \ref{lem: outside is non-minimal}, which gives the main idea of this paper.
The following example, illustrated in Figure \ref{fig:M3}, gives an idea of the proof.
\begin{example}
\label{ex: non-optimal curve}
Let $\gamma$  be a curve composed of two particles of mass $\frac{1}{2}$ moving independently such that $\gamma(0)=\frac{1}{2}(\delta_{1/3} + \delta_{2/3})$, $\gamma(\frac{1}{2})=\frac{1}{2}(\delta_{1/9} + \delta_{5/6})$ and $\gamma(1)=\frac{1}{2}(\delta_{1/3} + \delta_1)$.
\end{example}

It is clear that the curve $\gamma$ does not represent the optimal way to transport mass from $\frac{1}{2}(\delta_{1/3} + \delta_{2/3})$ to $\frac{1}{2}(\delta_{1/3} + \delta_{1})$. Indeed, the left particle moves around before coming back to its original position. Thus, it would have been more optimal for only the right particle to move from its initial position to its final position, as illustrated by the curve $\tilde{\gamma}$. 

\usetikzlibrary{math}
\tikzmath{\h1=0; \h2=-1.1; \h3=-2.2; \h4=-2.3; \l2=6.5;}
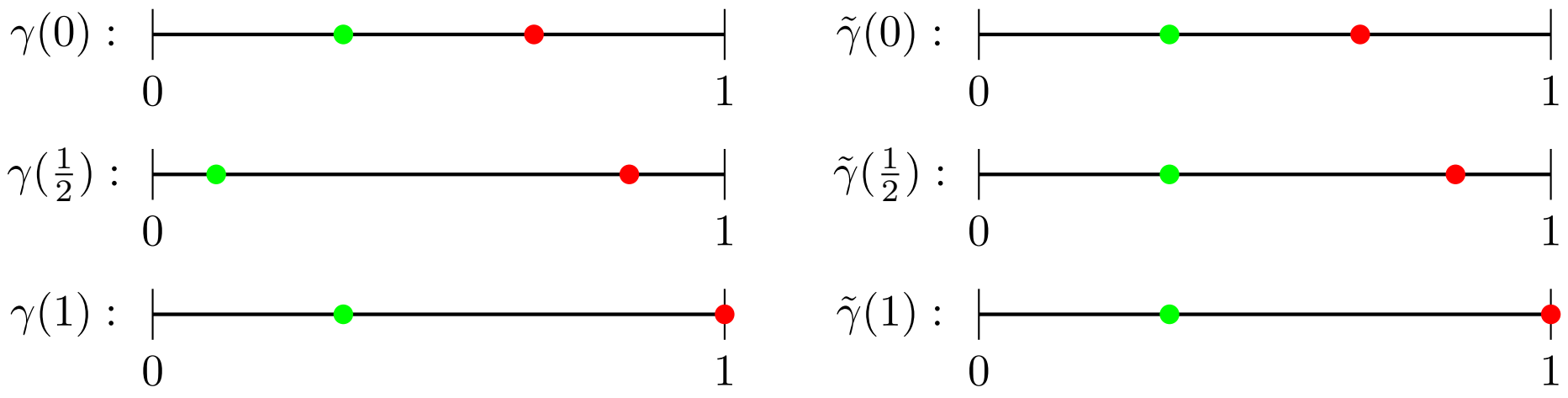
\begin{figure}
\centering
\begin{tikzpicture}[scale=1, every node/.style={font=\small}]

  \draw[thick] (0,\h1) -- (4.5,\h1);
  \draw (0,\h1+0.2) -- (0,\h1-0.2) node[below] {$0$};
  \draw (4.5,\h1+0.2) -- (4.5,\h1-0.2) node[below] {$1$};
  \filldraw[green] (1.5,\h1) circle (2pt) node[below=5pt] {};
  \filldraw[red] (3,\h1) circle (2pt) node[above=5pt] {};
  \node at (-0.7,\h1) {$\gamma(0):$};
  
  \draw[thick] (0,\h2) -- (4.5,\h2);
  \draw (0,\h2+0.2) -- (0,\h2-0.2) node[below] {$0$};
  \draw (4.5,\h2+0.2) -- (4.5,\h2-0.2) node[below] {$1$};
  \filldraw[green] (0.5,\h2) circle (2pt) node[below=5pt] {};
  \filldraw[red] (3.75,\h2) circle (2pt) node[above=5pt] {};
  \node at (-0.7,\h2) {$\gamma(\frac{1}{2}):$};
  
  \draw[thick] (0,\h3) -- (4.5,\h3);
  \draw (0,\h3+0.2) -- (0,\h3-0.2) node[below] {$0$};
  \draw (4.5,\h3+0.2) -- (4.5,\h3-0.2) node[below] {$1$};
  \filldraw[green] (1.5,\h3) circle (2pt) node[below=5pt] {};
  \filldraw[red] (4.5,\h3) circle (2pt) node[above=5pt] {};
  \node at (-0.7,\h3) {$\gamma(1):$};


  \draw[thick] (\l2+0,\h1) -- (\l2+4.5,\h1);
  \draw (\l2+0,\h1+0.2) -- (\l2+0,\h1-0.2) node[below] {$0$};
  \draw (\l2+4.5,\h1+0.2) -- (\l2+4.5,\h1-0.2) node[below] {$1$};
  \filldraw[green] (\l2+1.5,\h1) circle (2pt) node[below=5pt] {};
  \filldraw[red] (\l2+3,\h1) circle (2pt) node[above=5pt] {};
  \node at (\l2-0.7,\h1) {$\tilde{\gamma}(0):$};
  
  \draw[thick] (\l2+0,\h2) -- (\l2+4.5,\h2);
  \draw (\l2+0,\h2+0.2) -- (\l2+0,\h2-0.2) node[below] {$0$};
  \draw (\l2+4.5,\h2+0.2) -- (\l2+4.5,\h2-0.2) node[below] {$1$};
  \filldraw[green] (\l2+1.5,\h2) circle (2pt) node[below=5pt] {};
  \filldraw[red] (\l2+3.75,\h2) circle (2pt) node[above=5pt] {};
  \node at (\l2-0.7,\h2) {$\tilde{\gamma}(\frac{1}{2}):$};
  
  \draw[thick] (\l2+0,\h3) -- (\l2+4.5,\h3);
  \draw (\l2+0,\h3+0.2) -- (\l2+0,\h3-0.2) node[below] {$0$};
  \draw (\l2+4.5,\h3+0.2) -- (\l2+4.5,\h3-0.2) node[below] {$1$};
  \filldraw[green] (\l2+1.5,\h3) circle (2pt) node[below=5pt] {};
  \filldraw[red] (\l2+4.5,\h3) circle (2pt) node[above=5pt] {};
  \node at (\l2-0.7,\h3) {$\tilde{\gamma}(1):$};

\end{tikzpicture}
\caption{On the left, a curve $\gamma$ where the green mass moves around. On the right, a curve $\tilde{\gamma}$ which keeps the green mass constant, decreasing the variation of the curve. }
\label{fig:M3}
\end{figure}

We will use the idea in the following way: given a curve $\gamma$ between an adelphian pair of measures $(\mu, \nu)$, we will show that any change of mass outside of the set $[x_N, y_N]$ will lead to a variation of the curve which is strictly larger than the minimal variation between $\mu$ and $\nu$. Indeed, by adding the assumption that the signature of $\mu$ equals the signature of $\gamma$ when $\gamma$ changes mass, we can guarantee the mass on interior points of $\gamma$ is constant. Thus, any change of mass on the set $X \setminus [x_N, y_N]$ will arise by sending from one connected set to its complement; the following Lemma will use the topology of disjoint connected subsets of the line to show that such a set can be constructed in a way that its complement lies at a positive distance from itself.  


\begin{lemma}
\label{lem: separating B}
Consider a measure $\mu$ of an adelphian pair $(\mu, \nu)$, and a measure $\eta$ with $\sigma_{\eta}=\sigma_{\mu}$ such that for a measurable set $A \subset [0, x_N)$, we have $\eta(A)\neq \mu(A)$. Then there exists a set $B \subset [0, x_N)$ such that $\eta(B)\neq \mu(B)$ and $\mathfrak{d}(B, B^c)>0$. 
\end{lemma}
Here we consider $\mathfrak{d}$ the minimal distance between two sets, while $B^c$ is the complement of $B$ in $X$. 
\begin{proof}
As a first step, we show that we can assume that $A$ contains either all maximal closed non-degenerate intervals of $[0, x_N)$, or none. To see this, we first notice that if $I \in \mathcal{I}$ is an interval of $X$ with $I \cap [0, x_N) \neq \emptyset$, we have that $I \subset [0, x_N)$. This follows immediately from the assumption that $x_N$ is either a left endpoint or a residual point. Thus, for any $H \subset X$, $\mu(I \cap H)=\sum_{x_i \in I \cap H}\sigma_{\mu}(x_i) \leq \eta(I\cap H)$. The equality follows immediately from the adelphian nature of $\mu$, while the inequality comes from the preservation of the signature $\sigma_{\eta}=\sigma_{\mu}$. 

If  $\eta(A)>\mu(A)$, we thus have that 
$$
\eta(A \cup I)=\eta(A) + \eta(I \cap A^c) >\mu(A) + \mu(I \cap A^c)=\mu(A \cup I). 
$$ 
On the other hand, if $\eta(A)<\mu(A)$, we get
$$
\eta(A \setminus I)=\eta(A) -\eta(A \cap I) < \mu(A)- \mu(A \cap I))=\mu(A \setminus I).
$$
Set $\mathcal{I}_N \subset \mathcal{I}$ the union of all maximal non-degenerate intervals of $X$ which are also a subset of $[0, x_N)$.  
 By the calculations above, $\eta(A)>\mu(A)$ implies that $\eta(A \cup \mathcal{I}_N)> \mu(A \cup \mathcal{I}_N)$, while  $\eta(A)<\mu(A)$ implies that $\eta(A \setminus \mathcal{I}_N)< \mu(A \setminus \mathcal{I}_N)$. Thus we can assume that either $A=A \cup \mathcal{I}_N$ or $A = A \setminus \mathcal{I}_N$. In particular, no interval $I$ can intersect both $A$ and its complement $A^c$. 

This assumption plays a critical role in our second step where, to use the theory of totally disconnected sets (also known as sets with topological dimension zero), we collapse every interval of $X$ into a single point. That is we consider the set $\mathfrak{X}=X / \sim$ with the equivalence relation $x \sim y$ if there exists an interval $I \subset X$ such that $x, y \in I$; it is clear that $\mathfrak{X}$ is totally disconnected. Set $q: X \to \mathfrak{X}$ to be the quotient map.  Since $A  \subset [0, x_N)$ contains either every interval of $[0, x_N)$ or no interval, $q(A) \subset q([0, x_N))$ is a well defined Borel set on $\mathfrak{X}$ such that $\big( q_{\#}\gamma(t_0)\big)(q(A)) \neq \big( q_{\#}\gamma(0)\big)(q(A))$. If we can find a set $\mathfrak{B}\subset q([0, x_N))$ which is both open and closed in $\mathfrak{X}$ such that $\big( q_{\#}\gamma(t_0)\big)(\mathfrak{B}) \neq \big( q_{\#}\gamma(0)\big)(\mathfrak{B})$, then its pre-image $B:=q^{-1}(\mathfrak{B})$ concludes the proof. Indeed, by the definition of a push-forward, we then have that $\gamma(t_0)(B)\neq \gamma(0)(B)$, and by the properties of quotients $B$ is both open and closed in $X$, which immediately implies that $\mathfrak{d}(B, B^c)>0$. Thus we will finish the proof by showing that any set $X'$ which is topologically totally disconnected and admits a set $A \subset [0, x_N)$ with $\xi(A)-\xi'(A)=\alpha>0$ also admits a set $B \subset [0, x_N)$ with $\xi(B)>\xi'(B)$ and which is both open and closed. 

Since any Borel measure is regular, there exists an open measurable set $A_o \subset [0, x_N)$ with $A  \subset A_o$ such that $\xi(A_o) -\xi'(A_o)>\alpha/2$; by Ulam's Lemma, there exists a compact set $A_c \subset A$ such that $\xi(A_c)-\xi'(A_o)> \alpha/4$ . Since $X'$ is assumed to be totally disconnected and totally compact, it has topological dimension zero, and the open set $A_o$ admits a basis of sets which are both open and closed with respect to $X'$ (see \cite{Engelking} for details on sets of dimension zero). Since $A_c$ is a compact subset of $A_o$, the basis admits a finite subset covering $A_c$, and 
$A_c \subset \bigcup_{i=1}^N O_i=:B \subset A_o$. As a finite union, $B$ is both closed and open with respect to $X'$; furthermore
$$
\xi(B) \geq \xi(A_c)>\xi'(A_o) \geq \xi'(B),
$$ proving the lemma. 
\end{proof}
\begin{remark}
It is easy to see that the same result holds when switching $\mu$ with $\nu$ and considering $A \subset (y_N,1]$.  
\end{remark}

We can now finally give the proof of Lemma \ref{lem: outside is non-minimal}. 
The proof will be in two parts. First we decompose $\gamma$ into two curves (a "left" curve and a "right" curve), and show that the curve $\tilde{\gamma}$ given by replacing the "left" part of $\gamma$ by a constant measure (namely $\mu_{|[0, x_N)}$) gives a new curve between $\mu$ and $\nu$ with a variation less or equal to $E(\gamma)$. Second we use the previous Lemma to show how the difference in mass at $A$ present in $\gamma$ but not in $\tilde{\gamma}$ gives a strictly positive variation $C_0$. Thus we have that $E(\gamma) \geq E(\tilde{\gamma}) + C_0 \geq E(\mu, \nu) + C_0$, proving the Lemma. 

\begin{proof}[Proof of Lemma \ref{lem: outside is non-minimal}]
Denote $A \subset X \setminus [x_N, y_N]$ the set such that  $\gamma(t_0)(A) \neq \gamma(0)(A)$. Since the same inequality has to hold for either $A \cap [0, x_N)$ or $A \cap (y_N, 1]$, we can assume that $A$ is a subset of $[0, x_N)$ or of $(y_N, 1]$; in this proof we will consider the first case, the proof in the second case is similar.  
 Set $D=\gamma(0)([0, x_N))=(1-m_N)$. Consider the function $k: [0,1] \to X$ defined by 
\begin{align*}
k(t)=\inf \{k' \in X |\gamma(t)([0,k']) \geq D\}.
\end{align*}
Since $X$ is closed, the infimum is always attained in $X$. For example, we have that $k(0)=k(1)=x_{N-1}$ (unless $\mu$ is a Dirac mass, then $k(0)=0$). 

We start the proof by decomposing the curve $\gamma$ into two parts supported on $[0, k)$ and $(k, 1]$ respectively (as well as possibly on $k(t)$ for both parts), and investigate how optimal transport plans between points of the curve behave with respect to this decomposition. 

 We write $\gamma(t)$ in the following way: 
\begin{align*}
\gamma(t)&=\gamma(t)_{|[0, k(t)]} + \gamma(t)_{|(k(t), 1]} \\
&=\gamma(t)_{|[0, k(t)]}-(\gamma(t)([0, k(t)])-D)\delta_{k(t)}+(\gamma(t)([0, k(t)])-D)\delta_{k(t)}  + \gamma(t)_{|(k(t), 0]} \\
&=\gamma_1(t) + \gamma_2(t),
\end{align*}
with $\gamma_1(t)=\gamma(t)_{|[0, k(t)]}-(\gamma(t)([0, k(t)])-D)\delta_{k(t)}$ and $\gamma_2(t)=(\gamma(t)([0, k(t)])-D)\delta_{k(t)}  + \gamma(t)_{|(k(t), 1]}$. 
Notably, we have that $\gamma_1(0)=\gamma_1(1)=\mu_{|[0, x_N)}=\nu_{|[0, x_N)}$. 

It is easy to see from the definition that $\gamma_1(t)$ and $\gamma_2(t)$ are non-negative measures with $\gamma_1(t)(X)=D=1-\gamma_2(t)(X)$ for any $t \in [0,1]$. 

Consider $s, t\in [0,1]$ fixed, and let $\pi^{s,t}$ be an optimal transport plan between $\gamma(s)$ and $\gamma(t)$. Then we claim that there exist two non-negative measures $\pi_1^{s,t}$ and $\pi_2^{s,t}$ such that $\pi_1^{s,t}+ \pi_2^{s,t}=\pi^{s,t}$ and the marginals of $\pi^{s,t}_1$ (resp. $\pi^{s,t}_2$) are $\gamma_1(s)$ and $\gamma_1(t)$ (resp. $\gamma_2(s)$ and $\gamma_2(t)$).

To show this, we first notice that no mass can be sent by the transport plan $\pi^{s,t}$ from $[0, k(s))$ to $(k(t), 1]$, i.e. 
\begin{equation}
\label{eq: no mass transferred}
\pi^{s,t}([0, k(s)) \times (k(t), 1])=0.
\end{equation}
Indeed, assume by contradiction that $\pi^{s,t}([0, k(s)) \times (k(t), 1])>0$, and thus there exist $w, w' \in X$ with $w<k(s), w'>k(t)$ and $(w, w') \in \text{supp}(\pi^{s,t})$. Recall that by Lemma \ref{lem: optimal plan on line}, if $(v, v') \in \text{supp}(\pi^{s,t})$ with $v>w$, then $v' \geq w'$. 
Thus we have the following relations:
\begin{align*}
1-D&<1-\gamma(s)([0, w]) = \pi^{s,t}((w,1]  \times X)=\pi^{s,t}((w, 1] \times [w', 1]) \\
&\leq \pi^{s,t}(X \times [w',1])=\gamma(t)([w', 1]) \leq 1-D.
\end{align*}
 
Indeed, the first inequality comes from the definition of $k$ and the fact that $w<k(s)$, which implies that $\gamma(s)([0, w])<D$, while the third equality follows from Lemma \ref{lem: optimal plan on line}. Finally, the last inequality comes from the fact that $w'>k(t)$ and thus $[w', 1] \subset (k(t), 1]$. 

Since this inequality would give $1-D<1-D$, we have our desired contradiction, proving equation \eqref{eq: no mass transferred};  using the same method, we can also show that $\pi((k(s), 1] \times [0, k(t)))=0$.

We now decompose the optimal transport plan $\pi^{s,t}$ into two non-negative measures, $\pi_1^{s,t}$ and $\pi_2^{s,t}$, such that $\pi_1^{s,t}$ (resp. $\pi_2^{s,t}$) can be viewed as a weighted optimal transport plan between $\gamma_1(s)$ and $\gamma_1(t)$ (resp. $\gamma_2(s)$ and $\gamma_2(t)$). 

For this, we set 
$$
\pi^{s,t}_1=\pi^{s,t}_{|[0, k(s)) \times X} + \pi^{s,t}_{|\{k(s)\} \times [0, k(t))} + \alpha_1\delta_{(k(s), k(t))}
$$
with $\alpha_1=D-\gamma(s)([0, k(s)))-\pi^{s,t}(\{k(s)\} \times [0, k(t)))$, and
$$
\pi^{s,t}_2=\pi^{s,t}_{|(k(s), 1] \times X} + \pi^{s,t}_{|\{k(s)\} \times (k(t), 1] } + \alpha_2\delta_{(k(s), k(t))}
$$
with $\alpha_2=1-D-\gamma(s)((k(s), 1])-\pi^{s,t}(\{k(s)\} \times (k(t), 1])$. 

Then we have that 
\begin{align*}
\pi_1^{s,t} + \pi_2^{s,t}= \pi^{s,t}_{|(X \setminus \{k(s)\}) \times X} + \pi^{s,t}_{|\{k(s)\} \times (X \setminus \{k(t)\})} + (\alpha_1 + \alpha_2)\delta_{(k(s), k(t))}.
\end{align*}
As 
\begin{align*}
\alpha_1 + \alpha_2=\gamma(s)(\{k(s)\})-\pi^{s,t}(\{k(s) \} \times X \setminus \{k(t)\})=\pi^{s,t}(\{k(s)\} \times \{k(t)\}),
\end{align*}
we indeed have that $\pi^{s,t}_1+ \pi^{s,t}_2=\pi^{s,t}$. 
If we look at the first marginal of $\pi^{s,t}_1$, we get 
\begin{align*}
p_{1\#}\pi^{s,t}_1&=\gamma(s)_{|[0, k(s))} + \big(\pi^{s,t}(\{k(s)\} \times [0, k(t))) + \alpha_1 \big)\delta_{k(s)} \\
&=\gamma(s)_{|[0, k(s)]} + \big(\pi^{s,t}(\{k(s)\} \times [0, k(t))) + \alpha_1-\gamma(s)(\{k(s)\})\big)\delta_{k(s)}.
\end{align*}
Since 
$$
\alpha_1 + \pi^{s,t}(\{k(s)\} \times [0, k(t))) -\gamma(s)(\{k(s)\})=D-\gamma(s)([0, k(s)]),
$$ this indeed proves that $p_{1\#}\pi^{s,t}_1=\gamma_1(s)$. 
Using similar calculations, we get that $p_{2\#}\pi^{s,t}_1=\gamma_1(t)$, and thus $p_{1\#}\pi^{s,t}_2=\gamma_2(s)$, $p_{2\#}\pi^{s,t}_2=\gamma_2(t)$.

With this decomposition, we are now able to construct a comparison curve $\tilde{\gamma}$ which is $(\mu, \nu)$-admissible such that $E(\gamma) \geq E(\tilde{\gamma}) + C_0$ for some strictly positive constant. The intuition behind the construction is the following: we want to construct a curve $\tilde{\gamma}$ that leaves the mass on the set $[0, x_N)$ invariant, while the rest of the mass moves as closely to the original curve $\gamma$ as possible. In Example \ref{ex: non-optimal curve} we would set 
$\tilde{\gamma}(t)=\frac{1}{2}(\delta_{1/3} + \gamma_2(t)),$ with $\gamma_2(t)$ the curve describing the movement of the right particle. 

Since $\gamma_2$ is a curve which starts and ends supported on the set $[x_N, 1]$, giving mass to the set $[0, x_N)$ can only increase the variation of the total curve unnecessarily. Thus, whenever $\gamma_2$ gives mass to the set $[0, x_N)$, we instead "block" the mass at $x_N$; that is we pull-back the curve $\gamma_2$ by a function $T$ which will send any mass supported on $[0, x_N)$ to $x_N$, further decreasing the total variation of the comparison curve. Then $\tilde{\gamma}$ is a curve which is constant on $[0, x_N)$, and such that any movement on $[x_N, 1]$ comes from a movement of $\gamma$ on $[x_N, 1]$. The constant $C_0$ will then appear by investigating the movement of $\gamma$ on the set $A \subset [0, x_N)$.

Set $T: X \to X$ the function defined by 
\begin{align*}
T(x)=\begin{cases}
x &\text{ if } x \geq x_N \\
x_N &\text{ if } x<x_N
\end{cases}
\end{align*}

We define the comparison curve $\tilde{\gamma}: [0, 1] \to \mathcal{W}_p(X, d)$ as 
\begin{align*}
\tilde{\gamma}(t)=\gamma_1(0) + T_{\#}\gamma_2(t).
\end{align*} 
Notice that by the definition of $T$, if $k(t) \geq x_N$, we have $\tilde{\gamma}(t)=\gamma_1(0) + \gamma_2(t) $; it is also easy to see that $\tilde{\gamma}(0)=\mu,$ $\tilde{\gamma}(1)=\nu$.  

We new show that $\tilde{\gamma}$ is a $(\mu, \nu)-$admissible curve, in particular we prove for any $s,t \in [0,1]$ the inequality
\begin{equation}
\label{eq: tilde is admissible}
d^p_{\mathcal{W}_p}(\gamma(s), \gamma(t)) \geq d^p_{\mathcal{W}_p}(\tilde{\gamma}(s), \tilde{\gamma}(t)).
\end{equation}
 
Let $s, t\in [0, 1]$ be fixed, $\pi$ the optimal transport plan between $\gamma(s)$ and $\gamma(t)$, and $\pi_1, \pi_2$ the decomposition defined above. It is easy to see that the following is a transport plan between $\tilde{\gamma}(s)$ and $\tilde{\gamma}(t)$:
\[
\tilde{\pi}=(Id \times Id )_{\#}\gamma_1(0) + (T \times T)_{\#}\pi_2=\tilde{\pi}_1 + \tilde{\pi}_2.
\]
Indeed $p_{1\#}\tilde{\pi}=\gamma_1(0) + p_{1\#}(T \times T)_{\#}\pi_2=\tilde{\gamma}(s)$ and $p_{2\#}\tilde{\pi}=\tilde{\gamma}(t)$ (the property $p_1 \circ (T \times T)=(T \circ p_1)$ is a simple computation). 

To prove inequality \eqref{eq: tilde is admissible}, we compare the Kantorovich costs of $\pi$ and $\tilde{\pi}$: 
\begin{equation}
\label{eq:Kantorovich comparing}
K(\pi)-K(\tilde{\pi})=K(\pi_1) +K(\pi_2) -K(\tilde{\pi}_1)-K(\tilde{\pi}_2) \geq 0, 
\end{equation} since it is trivial that $K(\tilde{\pi}_1)=0$ and, as $T$ is a contraction, it also follows that $K(\pi_2) \geq K(\tilde{\pi}_2)$. As $\pi$ is an optimal transport plan between $\gamma(s)$ and $\gamma(t)$, and $\tilde{\pi}$ is a (not necessarily optimal) transport plan between $\tilde{\gamma}(s)$ and $\tilde{\gamma}(t)$, this inequality immediately proves inequality \eqref{eq: tilde is admissible}. 

Having constructed in this first part the comparison curve $\tilde{\gamma}$, we now prove in the second part that $E(\gamma) \geq E(\tilde{\gamma}) + C_0$; to do this, we show that the estimate \eqref{eq:Kantorovich comparing} can be made into a strict inequality. Instead of bounding the cost from below by $0$, we bound it by a positive constant depending on the difference of mass located at $A$. 

Consider $t_0$ given in the statement of the Lemma, and $A \subset [0, x_N)$ defined above. Setting $\eta=\gamma(t_0)$, Lemma \ref{lem: separating B} gives a set $B \subset [0, x_N)$ and $\beta>0$ such that $\mathfrak{d}(B, B^c)>\beta$ and $|\gamma(t_0)(B)-\gamma(0)(B)|>2D_0$ for some constant $D_0>0$. Since the curve $\gamma$ is $(\mu, \nu)$-admissible, it is $\frac{1}{p}$-H\"older continuous and there exists a constant $\delta_0$ such that for any $t \in (t_0-\delta_0, t_0+ \delta_0)$ we have that 
$$
|\gamma(t)(B)-\gamma(0)(B)| \geq D_0>0.
$$
Recall that $\beta$ and $D_0$ only depend on the measures $\gamma(0)=\mu$ and $\gamma(t_0)$.

Let $\Lambda$ be a partition of $[0,1]$ with mesh $\delta<\delta_0$. Then there exists $N$  such that $\lambda_N\leq t_0$ but $\lambda_{N+1}>t_0$ and $\lambda_N \in (t_0-\delta, t_0 + \delta)$. 

For every $i <M$ we consider $\pi^i$ an optimal transport plan between $\gamma(\lambda_i)$ and $\gamma(\lambda_{i+1})$. We decompose $\pi^i$ as before, $\pi^i=\pi^i_1 + \pi^i_2$ and define similarly 
\[
\tilde{\pi}^i=(Id \times Id )_{\#}\gamma_1(0) + (T \times T)\pi^i_2=\tilde{\pi}_1^i + \tilde{\pi}_2^i,
\] which is a transport plan between $\tilde{\gamma}(\lambda_i)$  and $\tilde{\gamma}(\lambda_{i+1})$. 

We now give a lower bound on $K(\pi^i)-K(\tilde{\pi}_2^i)$. 
Trivially, we have that $K(\pi_1^i) \geq K(\pi^i_{1|B^c \times B})$ and 
$$K(\pi_2^i)-K((T \times T)_{\#}\pi_2^i) \geq K(\pi^i_{2|B^c \times B})-K((T \times T)_{\#}(\pi^i_{2|B^c \times B})).$$

We also have that 
\begin{align*}
\gamma(\lambda_{i+1})(B)&=\pi^i(X \times B) = \pi^i(B \times B) + \pi^i(B^c \times B) \\
&\leq \pi^i(B \times B) + \pi^i(B \times B^c) + \pi^i(B^c \times B) =\pi^i(B^c \times B) + \gamma(\lambda_{i})(B), 
\end{align*}
and thus 
\[
\pi_1^i(B^c \times B)+ \pi_2^i(B^c \times B)  \geq \gamma(\lambda_{i+1})(B)- \gamma(\lambda_{i})(B).
\]

A similar argument gives the bound
\[
\pi_1^i(B \times B^c)+ \pi_2^i(B \times B^c)  \geq \gamma(\lambda_{i})(B)- \gamma(\lambda_{i+1})(B).
\]
Since for any $v\in B, v' \in B^c$ we have $d^p(v, v') > \beta^p$, we get the estimate 
\begin{align*}
&K(\pi^i_{|B^c \times B})-K((T \times T)_{\#}(\pi^i_{2|B^c\times B}))  \\
=&\iint_{B^c \times B}d^p(v, v')d\pi_1^i(v, v')+\iint_{B^c \times B}d^p(v, v')d\pi_2^i(v, v')-\iint_{B^c \times B}d^p(T(v), T(v'))d\pi_2^i(v, v') \\
=&\iint_{B^c \times B}d^p(v, v')d\pi_1^i(v, v')+\iint_{B^c \times B}d^p(v, v')-d^p(T(v), x_N)d\pi_2^i(v, v') \\
\geq& \beta^p (\pi_1^i(B^c \times B) + \pi_2^i(B^c \times B)) \geq \beta^p (\gamma(\lambda_{i+1})(B)-\gamma(\lambda_i)(B)).
\end{align*}
Here we used that $B \subset [0, x_N)$ (and thus $T(v')=x_N$ for any $v' \in B$) and that $x_N \notin B$; thus, if $(v, v') \in B^c \times B$, we have 
\begin{align*}
d^p(v, v')-d^p(T(v), x_N) = \begin{cases}
d^p(v, v')>\beta &\text{ if } v\leq x_N \\
d^p(v, v')-d^p(v, x_N) \geq d^p(x_N, v')>\beta &\text{ if } v >x_N.
\end{cases}
\end{align*}  

Therefore we finally get 
\begin{align*}
E_{\Lambda}(\gamma)-E_{\Lambda}(\tilde{\gamma})&=\sum_{i=0}^{M-1}d^p_{\mathcal{W}_p}(\gamma(\lambda_i), \gamma(\lambda_{i+1}))-d^p_{\mathcal{W}_p}(\tilde{\gamma}(\lambda_{i}), \tilde{\gamma}(\lambda_{i+1})) \\
&\geq \sum_{i=0}^{M-1}K(\pi^i)-K(\tilde{\pi}^i)\geq \sum_{i=0}^{N-1}K(\pi_{|B^c \times B}^i)-K((T \times T)_{\#}(\pi_{2|B^c \times B}^i)) \\
&\geq \sum_{i=0}^{N-1} \beta^p (\gamma(\lambda_{i+1})-\gamma(\lambda_i))=\beta^p (\gamma(\lambda_{N})(B)-\gamma(0)(B)).
\end{align*}
Repeating this argument by using the estimate $K(\pi^i) \geq K(\pi^i_{|B \times B^c})$ similarly gives the bound 
\[
E_{\Lambda}(\gamma)-E_{\Lambda}(\tilde{\gamma}) \geq \beta^p (\gamma(0)(B)-\gamma(\lambda_N)(B)), 
\]
and combining both gives us
\[
E_{\Lambda}(\gamma)-E_{\Lambda}(\tilde{\gamma}) \geq \beta^p |\gamma(0)(B)-\gamma(\lambda_N)(B)| \geq \beta^p D_0.
\]

Since the last term is independent of the partition, we have that for any partition with mesh $\delta<\delta_0$ we get 
\[
E_{\Lambda}(\gamma) \geq E_{\Lambda}(\tilde{\gamma}) + \beta^p D_0.
\] 
Taking the $\limsup$ on both sides gives the proof. 
\end{proof}
\bibliographystyle{abbrv}
\bibliography{On_Zero_One.bib} 
\end{document}